\documentclass[12pt]{amsart}
\usepackage{amsfonts}
\usepackage{amsmath}
\usepackage{amssymb}
\usepackage{graphicx}

\def\D{{\mathbb D}}  
\def\C{{\mathbb C}}  
\def\R{{\mathbb R}}

\def\({\left(}       \def\){\right)}

\newtheorem{prop}{\sc Proposition}
\newtheorem{lem}{\sc Lemma}
\newtheorem{thm}{\sc Theorem}
\newtheorem{cor}{\sc Corollary}

\newtheorem{other}{\sc Theorem}              
\newenvironment{pf}{\noindent{\textit{Proof. }}}{$\Box$ }

\DeclareMathOperator{\Arg}{Arg}

\begin{document}

\title[Structure and Growth of convex harmonic mappings]
{Structure and Sharp Growth Bounds for Convex Harmonic Mappings}

\author[I. Efraimidis]{Iason Efraimidis}
\address{Departamento de Matemáticas, Universidad Aut\'onoma de Madrid. 28049, Madrid, Spain.}
\email{iason.efraimidis@uam.es}
\author[R. Hern\'andez]{Rodrigo Hern\'andez}
\address{Facultad de Ingenier\'{\i}a y Ciencias, Universidad Adolfo Ib\'a\~nez. Av. Padre Hurtado 750, Vi\~na del Mar, Chile.} \email{rodrigo.hernandez@uai.cl}
\author[M. J. Mart\'in]{Mar\'{\i}a J. Mart\'{\i}n}
\address{Departamento de An\'alisis Matemático \& IMAULL, Universidad de La Laguna. Av.  Astrofísico Francisco Sánchez, s/n, 38200, La Laguna, Tenerife, Spain.} \email{maria.martin@ull.es}

\makeatletter
\@namedef{subjclassname@2020}{\textup{2020} Mathematics Subject Classification}
\makeatother

\date{\today}
\thanks{The first author was supported by Grant PID2025-168349NBI00 funded by MICIU/AEI/10.13039/501100011033/FEDER, UE (ERDF funds, EU) and by Project CIGE/2026/195 from Conselleria d'Educació, Cultura i Universitats, Generalitat Valenciana. The second and third authors were supported by Grant PID2024-160185NB-I00 funded by MICIU/AEI/10.13039/501100011033/FEDER, UE}

\begin{abstract} We investigate the structure of the class $\mathcal{K}_H^0$ of normalized, orientation-preserving harmonic mappings of the unit disk onto convex domains. We establish new results that reveal unexpected connections between this class and certain distinguished subclasses of convex harmonic mappings; thus, we provide a new perspective on extremal problems in the class $\mathcal{K}_H^0$. As an application, we obtain the sharp growth bounds for $\mathcal{K}_H^0$, thereby settling a conjecture of Duren. We also give an independent geometric proof of these bounds.
\end{abstract}

\maketitle
\date{\today}

\section*{Introduction}

Convexity plays a fundamental role in the theory of planar
harmonic mappings. Two classical results illustrate the close
interplay between convexity, harmonicity, and univalence:
the Rad\'o--Kneser--Choquet theorem \cite{Rad, Kne, Cho}, which guarantees the
univalence of the harmonic extension of a homeomorphism from
the unit circle onto the boundary of a convex Jordan domain,
and the shear construction of Clunie and Sheil-Small
\cite{C-SS}, which relates harmonic mappings onto domains
convex in a given direction to holomorphic mappings
with the same geometric property.

\par\smallskip
Every complex-valued harmonic mapping $f$ in the unit disk
$\mathbb D$ admits a decomposition $f=h+\overline{g}$,
where $h$ and $g$ are holomorphic in $\mathbb D$.
This decomposition is unique upon imposing the normalization
$g(0)=0$. By a classical theorem of Lewy \cite{Lewy},
a locally univalent harmonic mapping has a nonvanishing
Jacobian $J_f=|h'|^2-|g'|^2$. If, in addition, the mapping
is orientation-preserving, then $J_f>0$ throughout
$\mathbb D$. In this case, $h'$ never vanishes and the
analytic dilatation $\omega_f=g'/h'$ is  holomorphic
in $\mathbb D$ and satisfies $\omega_f(\D)\subset\D$.

\par\smallskip
In this paper, we study the class $\mathcal K_H^0$ of
orientation-preserving univalent harmonic mappings
$f=h+\overline{g}$ of $\mathbb D$ onto convex domains,
normalized by $h(0)=g(0)=0$, $h'(0)=1$, and $g'(0)=0$.
In particular, the dilatation of every mapping in
$\mathcal K_H^0$ fixes the origin.

\par\smallskip
The class $\mathcal K_H^0$ contains the classical class
$\mathcal K$ of normalized convex holomorphic mappings.
For functions $\varphi\in\mathcal K$, the classical growth
theorem states that
\[
\frac{|z|}{1+|z|}
\leq |\varphi(z)|
\leq \frac{|z|}{1-|z|},
\qquad z\in\mathbb D.
\]
See \cite[Theorem~2.2.8]{GK}, for example, for an elementary proof via Alexander's theorem which relates convexity to starlikeness.
Both estimates are sharp, with equality attained by the
half-plane mapping
\begin{equation}\label{eq-ell}
\ell(z)=\frac{z}{1-z},
\end{equation}
or by suitable rotations of it.

\par\smallskip
Determining the corresponding sharp bounds for convex
harmonic mappings is a considerably more delicate problem.
Since $\mathcal K_H^0$ is compact in the topology of locally
uniform convergence (see \cite{C-SS,Dur-harm}), the extremal
values are attained by mappings in this class.
In his monograph on harmonic mappings,
Duren \cite[p.~100]{Dur-harm} conjectured that both sharp
growth bounds for $\mathcal K_H^0$ are attained by the
harmonic half-plane mapping
\[
L(z)=\frac12\left[
(\ell+k)(z)+\overline{(\ell-k)(z)}
\right],
\]
where $\ell$ is given by \eqref{eq-ell} and $k$ is the
classical Koebe function defined in the unit disk by $k(z)=z/(1-z)^2$.
Equivalently,
\begin{equation}\label{eq-L}
L(z)=\operatorname{Re}\frac{z}{1-z}
+i\operatorname{Im}\frac{z}{(1-z)^2}.
\end{equation}

\par\smallskip
The geometry of the extremal loci of $\ell$ and $L$
reveals a qualitative difference between the two growth
problems. For the holomorphic
half-plane mapping $\ell$, the minimum and maximum moduli
on each circle $|z|=r$ are attained at $-r$ and $r$,
respectively, so that the corresponding extremal points
trace two fixed radial segments as $r$ varies.
The same is true of the analytic part of $L$, which is
extremal for the growth of the analytic parts of mappings
in $\mathcal K_H^0$ (see \cite{M-Growth}).
For the harmonic mapping $L$ itself, however, the arguments
of the extremal points depend on $r$, giving rise to
nonradial extremal curves. Explicit descriptions of these
curves are given in Remark~1 below.

\par\smallskip
Rather than addressing the growth problem in isolation,
we investigate a more general question concerning the
structure of $\mathcal K_H^0$: to what extent can information
about the entire class be recovered from simpler families
of convex harmonic mappings?

\par\smallskip
We show that, for each unimodular constant $\varepsilon$,
the family of holomorphic functions of the form
$h+\varepsilon g$, with $h+\overline{g}\in\mathcal K_H^0$,
remains unchanged when the harmonic mappings are restricted
to a suitable proper subclass of $\mathcal K_H^0$.
The mappings in this subclass are obtained, up to rotations,
by shearing conformal mappings onto half-planes and parallel
strips. Related families have been studied in different
contexts in \cite{Dorff,HS,HMPW}.

\par\smallskip
This structural connection is of independent interest, as it shows that a family with a considerably simpler description retains information about the analytic and co-analytic parts of the mappings in the entire class. It also provides a framework for approaching extremal problems in $\mathcal{K}_H^0$ through simpler families of convex harmonic mappings.

\par\smallskip
In the present paper, we exploit this structural approach to address the growth problem. More precisely, we show that the sharp growth bounds for $\mathcal{K}_H^0$ coincide with those for a smaller family of convex harmonic mappings whose dilatations are rotations of the unit disk. The analysis of this reduced extremal problem leads to the following theorem, which settles Duren’s conjecture.

For $0<r<1$, define
\begin{equation}\label{eq-bounds L}
m_L(r)=\min_{|z|=r}|L(z)|
\qquad\text{and}\qquad
M_L(r)=\max_{|z|=r}|L(z)|.
\end{equation}

\begin{thm}\label{thm-main}
Every $f\in\mathcal K_H^0$ satisfies
\begin{equation}\label{eq-desig-main}
m_L(r)\leq |f(z)|\leq M_L(r),
\qquad |z|=r.
\end{equation}
Both bounds are sharp for every $0<r<1$, with equality
attained by $L$ at suitable points of the circle $|z|=r$.
\end{thm}

\par\smallskip
{\sc Remark 1.}
The extremal quantities $m_L(r)$ and $M_L(r)$ in
\eqref{eq-bounds L} admit explicit expressions in terms
of $r$. To describe them, set
\[
\psi(r)=\frac13\arccos\left[
\left(\frac{1-r^2}{1+r^2}\right)^{3/2}
\right],
\qquad 0<r<1,
\]
where $\arccos$ denotes the principal branch of the
inverse cosine function, taking values in $[0,\pi]$.
Define
\[
t_m(r)=\arccos\left[
\frac{1+r^2}{2r}
+\frac{\sqrt{1-r^4}}{r}
\cos\left(\psi(r)-\frac{4\pi}{3}\right)
\right]
\]
and
\[
t_M(r)=\arccos\left[
\frac{1+r^2}{2r}
+\frac{\sqrt{1-r^4}}{r}
\cos\left(\psi(r)-\frac{2\pi}{3}\right)
\right].
\]
The minimum and maximum of $|L|$ on the circle
$|z|=r$ are attained at the conjugate pairs
$z=re^{\pm it_m(r)}$ and $z=re^{\pm it_M(r)}$,
respectively. In view of the identity
\[
|L(re^{it})|=
\frac{r\sqrt{
(\cos t-r)^2(1-2r\cos t+r^2)^2
+(1-r^2)^2\sin^2t}}
{(1-2r\cos t+r^2)^2},
\]
explicit expressions for $m_L(r)$ and $M_L(r)$ are
obtained by substituting $t=t_m(r)$ and $t=t_M(r)$,
respectively.

\par\smallskip
To obtain the formulas for $t_m(r)$ and $t_M(r)$,
we express $|L(re^{it})|^2$ as a rational function
of $\cos t$ and solve the cubic equation arising
from the critical point condition.

\par\smallskip
In addition to the proof of Theorem~\ref{thm-main}
based on the structural approach described above,
we give an independent geometric proof that exploits
the convexity of the image domain directly, without
reducing the problem to a smaller family of mappings.

\par\smallskip
The paper is organized as follows.
Section~\ref{sec-auxiliary} collects the preliminary
material and Section~\ref{sec-family} introduces
several distinguished subclasses of $\mathcal K_H^0$.
In Section~\ref{sec-structure}, we establish structural
properties of convex harmonic mappings that reveal
connections between these subclasses and the entire
class $\mathcal K_H^0$.
These results are used in Section~\ref{sec-F0}
to reduce the growth problem to a smaller  family of
mappings.
In Section~\ref{sec-final}, we reformulate the resulting
extremal problem in terms of trigonometric interpolation.
The sharp upper and lower growth bounds are established
in Sections~\ref{sec-upper-bound} and
\ref{sec-lower-bound}, respectively.
Finally, Section~\ref{sec-direct} provides an
independent geometric proof of Theorem~\ref{thm-main}.

\section{Some auxiliary results}\label{sec-auxiliary}

We collect some classical results and auxiliary tools
that will be used throughout the paper.

\subsection{Functions with positive real part}\label{ssec-P}
Let $\mathcal P$ denote the class of holomorphic functions
$p$ in $\D$ satisfying $p(0)=1$ and
$\operatorname{Re}p(z)>0$ for all $z\in\D$.
It is well known that $p\in\mathcal P$ if and only if
\begin{equation}\label{eq-p-delta}
p(z)=\frac{1+\delta(z)}{1-\delta(z)},
\qquad z\in\D,
\end{equation}
for some holomorphic self-map $\delta$ of $\D$ satisfying
$\delta(0)=0$ (see \cite[p.~28]{GK}).

\par\smallskip
By the Herglotz representation theorem, every
$p\in\mathcal P$ can be expressed as
\begin{equation}\label{eq-Herglotz P}
p(z)=\int_0^{2\pi}
\frac{1+e^{-i\theta}z}{1-e^{-i\theta}z}\,d\mu(\theta),
\qquad z\in\D,
\end{equation}
where $\mu$ is a probability measure on $[0,2\pi)$
(see \cite[pp.~22, 40]{Dur-univ}).

\par\smallskip
The following lemma extends \eqref{eq-p-delta} to
holomorphic functions taking values in a closed half-plane
bounded by a line through the origin
(see also \cite{R,BMW,HM}).

\begin{lem}\label{lem-q}
Let $q$ be holomorphic in $\D$, with $q(0)=1$, and
suppose that there exists $t\in\R$ such that
\begin{equation}\label{eq-q-rotada}
\operatorname{Re}\bigl(e^{it}q(z)\bigr)\geq 0,
\qquad z\in\D.
\end{equation}
Then there exists a holomorphic self-map $\delta$ of $\D$,
with $\delta(0)=0$, such that
\begin{equation}\label{eq-q}
q(z)=\frac{1+e^{-2it}\delta(z)}{1-\delta(z)},
\qquad z\in\D.
\end{equation}
\end{lem}

\begin{pf}
Setting $z=0$ in \eqref{eq-q-rotada} gives
$\cos t\geq 0$. If $\cos t=0$, the minimum principle
for harmonic functions implies that
$\operatorname{Re}(e^{it}q)$ vanishes identically in $\D$.
Since $q$ is holomorphic and $q(0)=1$, we conclude that
$q\equiv 1$. In this case, \eqref{eq-q} holds with
$\delta\equiv 0$.

\par\smallskip
Suppose now that $\cos t>0$. Then the function
\[
p(z)=\frac{e^{it}q(z)-i\sin t}{\cos t}
\]
belongs to $\mathcal P$. By \eqref{eq-p-delta}, there
exists a holomorphic self-map $\delta$ of $\D$ with
$\delta(0)=0$ such that
\[
e^{it}q(z)=\cos t\,\frac{1+\delta(z)}{1-\delta(z)}
+i\sin t.
\]
Rearranging this identity gives \eqref{eq-q}.
\end{pf}

\subsection{Functions convex in some direction}

A domain $\Omega$ in the complex plane is said to be
\emph{convex in the direction} $\theta\in[0,\pi)$ if its
intersection with every line parallel to the line through
$0$ and $e^{i\theta}$ is either an interval or empty.
Clearly, a domain is convex if and only if it is convex
in all directions. Moreover, every domain convex in some
direction is close-to-convex (see, for instance,
\cite{Pom-CtC} and the references therein).
A univalent complex-valued function $f$ in $\D$ is said
to be \emph{convex in the direction} $\theta$ if $f(\D)$
has this property.

\par\smallskip
Let $\varphi$ be a normalized univalent holomorphic
function in $\D$, with $\varphi(0)=0$ and $\varphi'(0)=1$,
whose image is convex in the direction $\theta$.
Then the function
\[
\varphi_\theta(z)=ie^{-i\theta}\varphi(-ie^{i\theta}z)
\]
has the same normalization and maps $\D$ onto a domain
convex in the vertical direction. Thus, when studying
functions convex in a given direction, it suffices to
consider the vertical case.

\par\smallskip
We denote by $CV(i)$ the class of normalized univalent
holomorphic functions in $\D$ whose images are convex
in the vertical direction. The following characterization
of this class is usually attributed to Royster and
Ziegler \cite{RZ} (see also \cite{K}), although it appears
to be implicit in Robertson's earlier work \cite{R2}
on functions starlike in one direction
(see \cite[p.~203]{G}).

\begin{other}\label{thm-RZ}
A normalized holomorphic function $\varphi$ in $\D$
belongs to $CV(i)$ if and only if there exist
$\mu\in[0,2\pi)$ and $\zeta\in\partial\D$ such that
\[
\operatorname{Re}\left\{
-ie^{i\mu}
(1-\zeta e^{-i\mu}z)
(1-\overline\zeta e^{-i\mu}z)
\varphi'(z)
\right\}\geq 0,
\qquad z\in\D.
\]
\end{other}

\par\smallskip
Combining Theorem~\ref{thm-RZ} with Lemma~\ref{lem-q},
we obtain the following representation for the derivatives
of functions in $CV(i)$.

\begin{lem}\label{lem-rep}
Let $\varphi\in CV(i)$. Then there exist
$\mu\in[0,2\pi)$, $\zeta\in\partial\D$, and a holomorphic
function $\delta:\D\to\D$ satisfying $\delta(0)=0$,
such that
\begin{equation}\label{eq-rep1}
\varphi'(z)=
\frac{1}{(1-\zeta e^{-i\mu}z)
(1-\overline\zeta e^{-i\mu}z)}
\frac{1-e^{-2i\mu}\delta(z)}
{1-\delta(z)},
\qquad z\in\D.
\end{equation}
\end{lem}

\begin{pf} By Theorem~\ref{thm-RZ}, there exist parameters $\mu$
and $\zeta$ as in the statement such that the function
\[
q(z)=(1-\zeta e^{-i\mu}z)
(1-\overline\zeta e^{-i\mu}z)\varphi'(z)
\]
satisfies $q(0)=1$ and
$\operatorname{Re}(-ie^{i\mu}q(z))\geq 0$ in $\D$.
Applying Lemma~\ref{lem-q} with $t=\mu-\pi/2$,
we obtain \eqref{eq-rep1}.
\end{pf}

\par\smallskip
For $r>0$, we denote by $\D_r$ the open disk centered
at the origin with radius $r$.
Unlike convexity, convexity in a fixed direction is
not necessarily preserved under restriction to
concentric subdisks of $\D$ (see \cite[Section 3.5]{Dur-harm}).
In fact, Goodman and Saff \cite{GS} constructed
a function in $CV(i)$ whose image of $\D_r$ fails
to be convex in the vertical direction for every
$\sqrt{2}-1<r<1$. They conjectured that $\sqrt{2}-1$ is the sharp
radius of convexity in the vertical direction for
the class $CV(i)$, a conjecture later proved
by Ruscheweyh and Salinas \cite{RS}.
By rotation, their result can be stated for an
arbitrary direction as follows.

\begin{other}\label{thm-Ruscheweyh}
Let $\varphi$ be a univalent holomorphic function
in $\D$ with $\varphi(0)=0$ and $\varphi'(0)=1$.
Assume that $\varphi$ is convex in the direction
$\theta$. Then, for every $0<r\leq\sqrt{2}-1$,
the function $\varphi_r$ defined by
$\varphi_r(z)=\varphi(rz)/r$ is also convex in
the direction $\theta$.
\end{other}

\subsection{Characterization of convex harmonic mappings}

The shear construction of Clunie and Sheil-Small
\cite[Theorem~5.3]{C-SS} states that a locally univalent,
orientation-preserving harmonic mapping
$f=h+\overline g$ in $\D$ is univalent and convex in
the direction $\theta$ if and only if the holomorphic
function $h-e^{2i\theta}g$ is univalent and convex
in the same direction.

As a consequence, we have the following characterization
of convex harmonic mappings
\cite[Theorem~5.7]{C-SS}.

\begin{other}\label{thm-CSS}
Let $f=h+\overline g$ be a locally univalent,
orientation-preserv\-ing harmonic mapping in $\D$,
with $h(0)=g(0)=0$, $h'(0)=1$, and $g'(0)=0$.
Then $f\in\mathcal K_H^0$ if and only if, for every
$\theta\in[0,\pi)$, the holomorphic function
$h-e^{2i\theta}g$ is convex in the direction $\theta$.
In particular, if $f\in\mathcal K_H^0$, then
$h-\varepsilon g$ is univalent for every
$\varepsilon\in\partial\D$.
\end{other}

\par\smallskip
Combining Theorems~\ref{thm-Ruscheweyh} and \ref{thm-CSS},
we see that, for every $f\in\mathcal K_H^0$ and every
$0<r\leq\sqrt{2}-1$, the mapping $f_r$ defined by
$f_r(z)=f(rz)/r$ also belongs to $\mathcal K_H^0$.
The radius $\sqrt{2}-1$ is sharp, as shown by the
function $L$ defined in \eqref{eq-L}
(see \cite[p.~46]{Dur-harm}).

\par\smallskip
Theorem~\ref{thm-CSS}, together with
Lemma~\ref{lem-rep}, allows us to describe
the derivatives of the analytic shears associated
with a mapping in $\mathcal K_H^0$.

\begin{prop}\label{thm-rep}
Let $f=h+\overline g\in\mathcal K_H^0$.
Then, for each $\theta\in[0,\pi)$, there exist
$\mu\in[0,2\pi)$, $\zeta\in\partial\D$, and a holomorphic
function $\delta:\D\to\D$ satisfying $\delta(0)=0$,
such that, for all $z\in\D$,
\[
h'(z)-e^{2i\theta}g'(z)
=
\frac{1}
{(1-i\zeta e^{-i(\mu+\theta)}z)
(1-i\overline\zeta e^{-i(\mu+\theta)}z)}
\frac{1-e^{-2i\mu}\delta(z)}
{1-\delta(z)}\,.
\]
\end{prop}

\begin{pf}
By Theorem~\ref{thm-CSS}, the function
$\Phi_\theta=h-e^{2i\theta}g$ is convex in the
direction $\theta$. Hence the normalized function
\[
\Psi_\theta(z)=ie^{-i\theta}\Phi_\theta(-ie^{i\theta}z)
\]
belongs to $CV(i)$.
By Lemma~\ref{lem-rep}, there exist
$\mu\in[0,2\pi)$, $\zeta\in\partial\D$, and a holomorphic
function $\widehat\delta:\D\to\D$ satisfying
$\widehat\delta(0)=0$, such that
\[
\Psi_\theta'(z)=
\frac{1}
{(1-\zeta e^{-i\mu}z)
(1-\overline\zeta e^{-i\mu}z)}
\frac{1-e^{-2i\mu}\widehat\delta(z)}
{1-\widehat\delta(z)}.
\]
Since $\Phi_\theta'(z)=\Psi_\theta'(ie^{-i\theta}z)$,
the desired formula follows by setting
$\delta(z)=\widehat\delta(ie^{-i\theta}z)$.
\end{pf}

\subsection{Supporting lines and distance to the boundary}

 Let $f$ be a continuous complex-valued injective
function in $\D$ with $f(0)=0$. For $0<r<1$, we continue to
write $\D_r=\{z\in\D\colon |z|<r\}$.
Since $f$ is a homeomorphism onto its image, we have
$\partial f(\D_r)=f(\partial\D_r)$ for every $0<r<1$. 
Therefore,
\[
\operatorname{dist}(0,\partial f(\D_r))
=\min_{|z|=r}|f(z)|.
\]
When $f(\D_r)$ is convex, this distance can also be
expressed in terms of supporting lines, as shown by
the following lemma.

\begin{lem}\label{lem:support}
Let $\Omega\subset\C$ be a bounded convex domain
containing the origin. Then
\[
\operatorname{dist}(0,\partial\Omega)
=\min_{|\xi|=1}\left(
\max_{w\in\overline\Omega}
\operatorname{Re}(\overline\xi w)\right).
\]
\end{lem}

\begin{pf}
Set $\rho=\operatorname{dist}(0,\partial\Omega)$.
Since $0\in\Omega$, we have $\rho>0$ and $\D_\rho\subset\Omega$.
Thus, $\overline{\D_\rho}\subset\overline\Omega$
and for every $\xi\in\partial\D$,
\[
\max_{w\in\overline\Omega}
\operatorname{Re}(\overline\xi w)
\geq \operatorname{Re}(\overline\xi\,\rho\,\xi)=\rho.
\]
\par\smallskip
For the reverse inequality, choose $w_0\in\partial\Omega$
such that $|w_0|=\rho$ and set $\xi_0=w_0/\rho$.
By convexity, there exists a supporting line of
$\overline\Omega$ at $w_0$. Since
$\overline{\D_\rho}\subset\overline\Omega$ and
$w_0\in\partial\D_\rho$, this line also supports
$\overline{\D_\rho}$ at $w_0$ and must therefore be tangent
to $\partial\D_\rho$ at that point.

\par\smallskip
The rotation $w\mapsto\overline{\xi_0}w$ takes $w_0$
to $\rho$ and transforms this supporting line into the
vertical line $\operatorname{Re}w=\rho$.
Since the rotated domain contains the origin, it lies
entirely to the left of this line. Thus, for all $w\in\overline\Omega$, we have $\operatorname{Re}(\overline{\xi_0}w)\leq \rho$. Equality holds at $w=w_0$, and hence
\[
\max_{w\in\overline\Omega}
\operatorname{Re}(\overline{\xi_0}w)=\rho,
\]
which completes the proof.
\end{pf}

\section{Distinguished subclasses of convex harmonic mappings}
\label{sec-family}

In this section, we introduce several subclasses of
$\mathcal K_H^0$ that will play a central role in our
study of convex harmonic mappings.

\subsection{The families $\mathcal F$ and $\mathcal F_0$}

The mapping $L$ defined in \eqref{eq-L} can also be
described in terms of the shear construction of Clunie
and Sheil-Small \cite{C-SS}. Indeed, writing
$L=H+\overline G$, its analytic and co-analytic parts
are determined by the system
\[
\begin{cases}
H'(z)+G'(z)=\dfrac{1}{(1-z)^2},\\[2mm]
G'(z)=-zH'(z),
\end{cases}
\qquad z\in\D,
\]
together with the conditions $H(0)=G(0)=0$.
In particular, the dilatation of $L$ is given by
$\omega_L(z)=-z$.

\par\smallskip
The following result, proved in \cite{FHM}, shows that
$L$ belongs to a considerably larger family of convex
harmonic mappings.

\begin{other}\label{thm-FHM}
Let $\omega:\D\to\D$ be a holomorphic function
satisfying $\omega(0)=0$ and let $\lambda\in\partial\D$.
Then the harmonic mapping $f=h+\overline g$ determined
by $h(0)=g(0)=0$ and
\begin{equation}\label{eq-FHM}
\begin{cases}
h'(z)+g'(z)=
\dfrac{1}{(1+\lambda z)(1+\overline\lambda z)},\\[2mm]
g'(z)=\omega(z)h'(z),
\end{cases}
\qquad z\in\D,
\end{equation}
belongs to $\mathcal K_H^0$.
\end{other}

\par\smallskip
Motivated by this result, we denote by $\mathcal F$
the family of all mappings $f=h+\overline g$ in
$\mathcal K_H^0$ for which there exists
$\lambda\in\partial\D$ such that
\begin{equation}\label{eq-FHM2}
h'(z)+g'(z)=
\frac{1}{(1+\lambda z)(1+\overline\lambda z)},
\qquad z\in\D.
\end{equation}
Thus, for each fixed $\lambda\in\partial\D$, the
corresponding mappings in $\mathcal F$ are obtained
by allowing arbitrary holomorphic dilatations
$\omega:\D\to\D$ satisfying $\omega(0)=0$.

\par\smallskip
Among the mappings in $\mathcal F$, those whose
dilatations are rotations of the unit disk will be
of particular interest. We denote this subfamily by
$\mathcal F_0$, that is,
\[
\mathcal F_0=
\left\{
f\in\mathcal F:
\omega_f(z)=\mu z
\text{ for some }\mu\in\partial\D
\right\}.
\]
Equivalently, the mappings $f=h+\overline g$ in
$\mathcal F_0$ are determined by the system
\begin{equation}\label{eq-system F0}
\begin{cases}
h'(z)+g'(z)=
\dfrac{1}{(1+\lambda z)(1+\overline\lambda z)},\\[2mm]
g'(z)=\mu z h'(z),
\end{cases}
\qquad z\in\D,
\end{equation}
where $\lambda,\mu\in\partial\D$, together with
$h(0)=g(0)=0$. In particular, $L\in\mathcal F_0$,
corresponding to $\lambda=\mu=-1$.

\par\smallskip
The families $\mathcal F$ and $\mathcal F_0$ were
considered in \cite{Dorff}, where their connection
with the mappings previously studied by Hengartner
and Schober \cite{HS} was also pointed out.
More recently, the family $\mathcal F$ has arisen
in the study of harmonic shears that preserve
convexity independently of the choice of the
dilatation (see \cite{HMPW}). For more general results on harmonic mappings
with prescribed dilatation, see \cite{HS2}.

\subsection{Rotation-invariant families}

Unlike $\mathcal K_H^0$, the families $\mathcal F$
and $\mathcal F_0$ are not invariant under rotations.
It is therefore natural to consider their extensions
obtained by allowing rotations of their elements.

\par\smallskip
Given $f=h+\overline g\in\mathcal K_H^0$ and
$\eta\in\partial\D$, we define the rotation of $f$
associated with $\eta$ by
\[
f_\eta(z)=\overline\eta f(\eta z),
\qquad z\in\D.
\]

Clearly, $f_\eta\in\mathcal K_H^0$.
Writing $f_\eta=h_\eta+\overline{g_\eta}$, we have
$h_\eta(z)=\overline\eta h(\eta z)$ and
$g_\eta(z)=\eta g(\eta z)$. Therefore,
$
h_\eta'(z)=h'(\eta z)$ and $g_\eta'(z)=\eta^2g'(\eta z)$.
In particular, the dilatation transforms according to
\[
\omega_{f_\eta}(z)=\eta^2\omega_f(\eta z).
\]

\par\smallskip
We denote by $\mathcal F^R$ and $\mathcal F_0^R$
the rotation-invariant families generated by
$\mathcal F$ and $\mathcal F_0$, respectively:
\[
\mathcal F^R=
\{f_\eta:f\in\mathcal F,\ \eta\in\partial\D\}
\quad\text{and}\quad
\mathcal F_0^R=
\{f_\eta:f\in\mathcal F_0,\ \eta\in\partial\D\}.
\]
It follows from \eqref{eq-FHM2} that a mapping
$f=h+\overline g\in\mathcal K_H^0$ belongs to
$\mathcal F^R$ if and only if there exist
$\eta,\lambda\in\partial\D$ such that
\begin{equation}\label{eq-F}
h'(z)+\overline\eta^{\,2}g'(z)
=
\frac{1}{(1+\lambda\eta z)
(1+\overline\lambda\eta z)},
\qquad z\in\D.
\end{equation}

\par\smallskip
Since the dilatation of a mapping in $\mathcal F_0$
remains a rotation of the unit disk under the above
transformation, we also have
\[
\mathcal F_0^R=
\left\{
f\in\mathcal F^R:
\omega_f(z)=\mu z
\text{ for some }\mu\in\partial\D
\right\}.
\]
The four families thus satisfy the inclusions
\begin{equation}\label{eq-inclusions}
\mathcal F_0\subset\mathcal F
\subset\mathcal F^R\subset\mathcal K_H^0\quad\text{and}\quad
\mathcal F_0\subset\mathcal F_0^R
\subset\mathcal F^R.
\end{equation}

\par\smallskip
All four families are compact with respect to the
topology of locally uniform convergence in $\D$.
Indeed, by Montel's theorem and the Schwarz lemma,
the family of holomorphic self-maps of $\D$ fixing
the origin is compact.
Moreover, it follows from \eqref{eq-FHM} that the
mappings in $\mathcal F$ depend continuously on
the parameters $\lambda$ and $\omega$.
Hence $\mathcal F$ is compact, as is $\mathcal F_0$,
whose elements are parametrized by
$(\lambda,\mu)\in\partial\D\times\partial\D$.
The compactness of $\mathcal F^R$ and $\mathcal F_0^R$
then follows from that of $\mathcal F$ and
$\mathcal F_0$, respectively, and the joint continuity
of the transformation $(f,\eta)\mapsto f_\eta$.

\par\smallskip
It is important to observe that all four families
are proper subclasses of $\mathcal K_H^0$.
Indeed, by \eqref{eq-F} and the classical analytic
criterion for convexity, every mapping
$f=h+\overline g\in\mathcal F^R$ has the property
that, for some $\eta\in\partial\D$, the holomorphic
function $h+\overline\eta^{\,2}g$ maps $\D$ onto
a convex domain.
However, it was shown in \cite{KPX} that there exist
mappings $f=h+\overline g\in\mathcal K_H^0$ for which
$h+\varepsilon g$ is not convex for any $\varepsilon\in\partial\D$.
Therefore, $\mathcal F^R$ is strictly contained in
$\mathcal K_H^0$, and hence so are $\mathcal F$,
$\mathcal F_0^R$, and $\mathcal F_0$.

\section{Structural properties of convex harmonic mappings}
\label{sec-structure}

In this section, we establish several structural
properties of convex harmonic mappings that reveal
connections between $\mathcal K_H^0$ and the
distinguished subclasses introduced in
Section~\ref{sec-family}.
We first prove a fundamental theorem concerning
the analytic shears associated with mappings in
$\mathcal K_H^0$.
We then investigate the role of rotational
dilatations and study the structure of families
of mappings having a common analytic shear.

\subsection{A fundamental theorem on analytic shears}

As shown in Section~\ref{sec-family}, the family
$\mathcal F^R$ is a proper subclass of
$\mathcal K_H^0$.
Nevertheless, the following theorem establishes
a strong connection between these two families:
for each fixed direction $\theta$, the analytic
shears in that direction associated with mappings
in $\mathcal K_H^0$ are precisely those associated
with mappings in $\mathcal F^R$.

\begin{thm}\label{thm-main1}
For every fixed $\varepsilon\in\partial\D$, we have
\begin{equation}\label{eq:shear-families}
\{h+\varepsilon g:
h+\overline g\in\mathcal K_H^0\}=
\{H+\varepsilon G:
H+\overline G\in\mathcal F^R\}.
\end{equation}
Equivalently, for every
$f=h+\overline g\in\mathcal K_H^0$ and every
$\theta\in[0,\pi)$, there exists a mapping
$F=H+\overline G\in\mathcal F^R$ such that
\[
h-e^{2i\theta}g=H-e^{2i\theta}G.
\]
\end{thm}

\begin{pf}
Let $f=h+\overline g\in\mathcal K_H^0$ and fix
$\theta\in[0,\pi)$.
By Proposition~\ref{thm-rep}, there exist
$\mu\in[0,2\pi)$, $\zeta\in\partial\D$, and a
holomorphic function $\delta:\D\to\D$ satisfying
$\delta(0)=0$, such that, for all $z\in\D$,
\begin{equation}\label{eq-fi}
\begin{aligned}
\Phi_\theta'(z)
&:=h'(z)-e^{2i\theta}g'(z)\\
&=
\frac{1}
{(1-i\zeta e^{-i(\mu+\theta)}z)
(1-i\overline\zeta e^{-i(\mu+\theta)}z)}
\frac{1-e^{-2i\mu}\delta(z)}
{1-\delta(z)}\,.
\end{aligned}
\end{equation}

We shall construct a harmonic mapping $F=H+\overline G$
having the prescribed analytic shear $\Phi_\theta$ and such
that a suitable normalized rotation of $F$ belongs to $\mathcal F$.
\par\smallskip
Set $\eta=-ie^{-i(\mu+\theta)}$ and consider
the harmonic mapping $F=H+\overline G$ determined
by the system
\[
\begin{cases}
H'(z)=
\dfrac{1}
{(1+\zeta\eta z)(1+\overline\zeta\eta z)
(1-\delta(z))},\\[3mm]
G'(z)=e^{-2i(\mu+\theta)}\delta(z)H'(z),
\end{cases}
\qquad z\in\D,
\]
together with the conditions $H(0)=G(0)=0$.

\par\smallskip
Since $H'$ does not vanish in $\D$ and the
dilatation of $F$ is given by $\omega_F(z)=e^{-2i(\mu+\theta)}\delta(z),$
the mapping $F$ is locally univalent and
orientation-preserving in $\D$.
Moreover, $H'(0)=1$ and $G'(0)=0$.

\par\smallskip
Taking into account that
$\overline\eta^{\,2}=-e^{2i(\mu+\theta)}$,
we obtain
\[
H'(z)+\overline\eta^{\,2}G'(z)
=H'(z)(1-\delta(z))
=
\frac{1}
{(1+\zeta\eta z)(1+\overline\zeta\eta z)}.
\]
Consider now the harmonic mapping
$\widetilde F(z)=\eta F(\overline\eta z)$, and write
$\widetilde F=\widetilde H+\overline{\widetilde G}$.
Then
\[
\widetilde H'(z)+\widetilde G'(z)
=H'(\overline\eta z)
+\overline\eta^{\,2}G'(\overline\eta z)=
\frac{1}
{(1+\zeta z)(1+\overline\zeta z)}.
\]
Moreover, the dilatation of $\widetilde F$ is given by $\omega_{\widetilde F}(z)
=-\delta(\overline\eta z).$ Hence $\widetilde F$ satisfies the hypotheses of
Theorem~\ref{thm-FHM} with $\lambda=\zeta$,
and therefore belongs to $\mathcal F$.
Since $F=(\widetilde F)_\eta$, we conclude that
$F\in\mathcal F^R$.

\par\smallskip
On the other hand, by the definition of $H'$ and
$G'$ and by \eqref{eq-fi}, we have
\[
\begin{aligned}
H'(z)-e^{2i\theta}G'(z)
&=H'(z)(1-e^{-2i\mu}\delta(z))=\Phi_\theta'(z)\\
&=h'(z)-e^{2i\theta}g'(z).
\end{aligned}
\]
Since $H(0)=G(0)=h(0)=g(0)=0$, integration yields
\[
H-e^{2i\theta}G=h-e^{2i\theta}g.
\]
As $-e^{2i\theta}$ ranges over $\partial\D$ when
$\theta$ ranges over $[0,\pi)$, this proves the
inclusion from left to right in
\eqref{eq:shear-families}.
The reverse inclusion follows immediately from
$\mathcal F^R\subset\mathcal K_H^0$.
\end{pf}

\par\smallskip
Theorem~\ref{thm-main1} reveals a striking structural
feature of $\mathcal K_H^0$: although $\mathcal F^R$
is a proper subclass of $\mathcal K_H^0$, the two
families are indistinguishable in terms of their
analytic shears in any fixed direction.

\subsection{Pointwise reduction to rotational dilatations}
\label{ssec-rotational-dilatations}

We now investigate the role of rotational dilatations
in the structure of convex harmonic mappings.
The following result shows that, at any prescribed
point of the unit disk, the value of a convex harmonic
mapping can be reproduced by a harmonic mapping whose
dilatation is a rotation of the unit disk, while
preserving the sum of its analytic and co-analytic
parts.

\begin{prop}\label{prop-surprise}
Let $f=h+\overline g\in\mathcal K_H^0$.
Then, for each $z_0\in\D$, there exists a normalized,
orientation-preserving harmonic mapping
$f_0=h_0+\overline{g_0}$ in $\D$, univalent and
convex in the vertical direction, whose dilatation
is a rotation of the unit disk and such that
\[
h_0+g_0=h+g
\quad\text{and}\quad
f_0(z_0)=f(z_0).
\]

\par\smallskip
Moreover, if $f\in\mathcal F$, then
$f_0$ belongs to $\mathcal F_0$.

\par\smallskip
If $f\in\mathcal F^R$, then there exists a constant
$\varepsilon\in\partial\D$ such that, for every
$z_0\in\D$, there is a mapping
$F=H+\overline G\in\mathcal F_0^R$ satisfying
\begin{equation}\label{eq:pointwise-rotation-R}
H+\varepsilon G=h+\varepsilon g
\quad\text{and}\quad
F(z_0)=f(z_0).
\end{equation}
\end{prop}

\begin{pf}
Let $\varphi=h+g$ and let $\omega_f$ denote the
dilatation of $f$. We have
\[
h'-g'=\varphi'\frac{1-\omega_f}{1+\omega_f}.
\]
Since the function $p=(1-\omega_f)/(1+\omega_f)$
belongs to $\mathcal P$, the Herglotz representation
\eqref{eq-Herglotz P} yields
\[
h'(z)-g'(z)
=
\varphi'(z)
\int_0^{2\pi}
\frac{1+e^{-it}z}{1-e^{-it}z}\,d\mu(t),
\qquad z\in\D,
\]
where $\mu$ is a probability measure on $[0,2\pi)$.

\par\smallskip
Fix $z_0\in\D$ and define
\[
I(t)=
\int_0^{z_0}
\varphi'(w)\frac{1+e^{-it}w}{1-e^{-it}w}\,dw,
\qquad t\in[0,2\pi],
\]
where the integral is taken along the segment
joining $0$ and $z_0$.
Since the integrand is continuous on the compact
set $[0,z_0]\times[0,2\pi]$, the function $I$ is
continuous and, by Fubini's theorem and the fundamental theorem of calculus,
\[
h(z_0)-g(z_0)=\int_0^{z_0} \left(h'(w)-g'(w)\right)\, dw
=
\int_0^{2\pi} I(t)\,d\mu(t).
\]
In particular,
\begin{equation}\label{eq-im-prop 3}
\operatorname{Im}(h(z_0)-g(z_0))
=
\int_0^{2\pi}\operatorname{Im}I(t)\,d\mu(t).
\end{equation}
Since $\mu$ is a probability measure, the integral
on the right-hand side in \eqref{eq-im-prop 3} lies between the minimum
and the maximum of $\operatorname{Im}I$ on
$[0,2\pi]$. By continuity, there exists
$t_0\in[0,2\pi]$ such that
\begin{equation}\label{eq-Imaginary}
\operatorname{Im}(h(z_0)-g(z_0))
=
\operatorname{Im}I(t_0).
\end{equation}

\par\smallskip
Consider now the harmonic mapping
$f_0=h_0+\overline{g_0}$ determined by the system
\[
\begin{cases}
h_0'(z)+g_0'(z)=\varphi'(z),\\[2mm]
g_0'(z)=-e^{-it_0}zh_0'(z),
\end{cases}
\qquad z\in\D,
\]
together with the conditions $h_0(0)=g_0(0)=0$. 

\par\smallskip
Since $f\in\mathcal K_H^0$, Theorem~\ref{thm-CSS}
implies that $\varphi$ is univalent and convex in
the vertical direction. 
By construction, $f_0$ is normalized, locally
univalent, and orientation-preserving, with
dilatation $\omega_{f_0}(z)=-e^{-it_0}z$.
Since $h_0+g_0=\varphi$, the shear construction
of Clunie and Sheil-Small implies that $f_0$ is
univalent and convex in the vertical direction.

\par\smallskip
It remains to show that $f_0(z_0)=f(z_0)$.
Since $h_0+g_0=h+g$, we have $\operatorname{Re}f_0(z)=\operatorname{Re}f(z)$, $z\in\D.$ On the other hand,
\[
h_0'(z)-g_0'(z)
=
\varphi'(z)\frac{1+e^{-it_0}z}{1-e^{-it_0}z},
\]
and hence $h_0(z_0)-g_0(z_0)=I(t_0)$.
It follows from \eqref{eq-Imaginary} that
\[
\operatorname{Im}f_0(z_0)
=\operatorname{Im}(h_0(z_0)-g_0(z_0))=\operatorname{Im}(h(z_0)-g(z_0))=\operatorname{Im}f(z_0).
\]
Therefore, $f_0(z_0)=f(z_0)$.

\par\smallskip
If, in addition, $f\in\mathcal F$, then, by
\eqref{eq-FHM2}, there exists $\lambda\in\partial\D$
such that
\[
\varphi'(z)=
\frac{1}{(1+\lambda z)(1+\overline\lambda z)}.
\]
Since $h_0'+g_0'=\varphi'$ and $\omega_{f_0}$
is a rotation of the unit disk, it follows from
\eqref{eq-system F0} and Theorem~\ref{thm-FHM}
that $f_0\in\mathcal F_0$.

\par\smallskip
Finally, suppose that $f\in\mathcal F^R$.
Then $f$ is a rotation of a function $P=A+\overline B$ in $\mathcal F$ and we can write  $f=P_\eta$ for some
$\eta\in\partial\D$.
Fix such a representation of $f$ and set
$\varepsilon=\overline\eta^{\,2}$.
Given any $z_0\in\D$, the preceding argument,
applied to $P$ at the point $\eta z_0$, yields
a mapping $P_0=A_0+\overline {B_0}\in\mathcal F_0$
such that
\[
A_0+B_0=A+B
\quad\text{and}\quad
P_0(\eta z_0)=P(\eta z_0).
\]
Set $F=(P_0)_\eta=H+\overline G$.
Then $F\in\mathcal F_0^R$ and
\[
F(z_0)=\overline\eta P_0(\eta z_0)
=\overline\eta P(\eta z_0)=f(z_0).
\]
Moreover, by the transformation formulas for the
analytic and co-analytic parts under rotations,
\[
\begin{aligned}
H(z)+\overline\eta^{\,2}G(z)
&=\overline\eta(A_0(\eta z)+B_0(\eta z))=\overline\eta(A(\eta z)+B(\eta z))\\
&=h(z)+\overline\eta^{\,2}g(z).
\end{aligned}
\]
Thus \eqref{eq:pointwise-rotation-R} holds with
$\varepsilon=\overline\eta^{\,2}$, which is
independent of $z_0$.
\end{pf}

\par\smallskip
For mappings in $\mathcal F$ and $\mathcal F^R$,
Proposition~\ref{prop-surprise} shows that restricting
the dilatations to rotations of the unit disk
does not alter the set of values attained at any
fixed point. In fact, the pointwise reduction in Proposition~\ref{prop-surprise} can
be carried out while preserving a common analytic
shear, as the following corollary shows.

\begin{cor}\label{cor:pointwise-F0}
For every $z\in\D$ and every holomorphic function
$\varphi$ in $\D$, we have
\[
\begin{aligned}
&\{F(z):F=H+\overline G\in\mathcal F,\ H+G=\varphi\}\\
&\qquad=
\{F(z):F=H+\overline G\in\mathcal F_0,\ H+G=\varphi\}.
\end{aligned}
\]
In particular, for every $z\in\D$,
\begin{equation}\label{eq:pointwise-F0}
\{F(z):F\in\mathcal F\}
=
\{F(z):F\in\mathcal F_0\}
\end{equation}
and
\begin{equation}\label{eq:pointwise-F0R}
\{F(z):F\in\mathcal F^R\}
=
\{F(z):F\in\mathcal F_0^R\}.
\end{equation}
\end{cor}

\begin{pf}
The first equality follows directly from
Proposition~\ref{prop-surprise} and the inclusion
$\mathcal F_0\subset\mathcal F$.
Taking the union over all possible functions
$\varphi$ yields \eqref{eq:pointwise-F0}.
Similarly, \eqref{eq:pointwise-F0R} follows from
Proposition~\ref{prop-surprise} and the inclusion
$\mathcal F_0^R\subset\mathcal F^R$.
\end{pf}

\subsection{Families with a common analytic shear}
\label{ssec-common-shear}

We now turn to the structure of families of convex
harmonic mappings having a prescribed analytic shear.
Given a normalized holomorphic function $\Phi$ in
$\D$ and a constant $\varepsilon\in\partial\D$,
we consider the families
\[
\mathcal K_{\Phi,\varepsilon}
=
\{f=h+\overline g\in\mathcal K_H^0:
h+\varepsilon g=\Phi\}
\]
and
\[
\mathcal R_{\Phi,\varepsilon}
=
\{F=H+\overline G\in\mathcal F^R:
H+\varepsilon G=\Phi\}.
\]

\par\smallskip
By Theorem~\ref{thm-main1}, these two families
are either both empty or both nonempty.

\par\smallskip
Our first result shows that prescribing an analytic
shear gives rise to a convex subfamily of
$\mathcal K_H^0$.

\begin{lem}\label{lem:common-shear}
The family $\mathcal K_{\Phi,\varepsilon}$ is convex.
That is, if $f_1,f_2\in\mathcal K_{\Phi,\varepsilon}$,
then
\[
(1-t)f_1+tf_2\in\mathcal K_{\Phi,\varepsilon}
\]
for every $t\in[0,1]$.
\end{lem}

\begin{pf}
Write $\varepsilon=e^{2i\alpha}$ and let
$f_j=h_j+\overline{g_j}\in\mathcal K_{\Phi,\varepsilon}$,
$j=1,2$.
Set $W_j=e^{-i\alpha}f_j$ and
$\varphi=e^{-i\alpha}\Phi$.
Since
\[
\Phi=h_j+e^{2i\alpha}g_j,
\qquad j=1,2,
\]
the shear construction of Clunie and Sheil-Small
implies that $\varphi$ is univalent and that
$\Omega=\varphi(\D)$ is convex in the vertical
direction.

\par\smallskip
Moreover, since
$\operatorname{Re}W_j=\operatorname{Re}\varphi$,
we may write
\[
W_j\circ\varphi^{-1}(x+iy)=x+iV_j(x,y),
\qquad x+iy\in\Omega.
\]
By the chain rule,
\[
\frac{\partial V_j}{\partial y}
=
\frac{J_{f_j}\circ\varphi^{-1}}
{|\varphi'\circ\varphi^{-1}|^2}>0.
\]

\par\smallskip
Fix $t\in(0,1)$ and set
\[
W_t=(1-t)W_1+tW_2,
\qquad
V_t=(1-t)V_1+tV_2.
\]
Then
\[
\begin{aligned}
W_t\circ\varphi^{-1}(x+iy)
&=(1-t)W_1\circ\varphi^{-1}(x+iy)
+tW_2\circ\varphi^{-1}(x+iy)\\
&=x+iV_t(x,y)
\end{aligned}
\]
and
\[
\frac{\partial V_t}{\partial y}
=
(1-t)\frac{\partial V_1}{\partial y}
+t\frac{\partial V_2}{\partial y}>0.
\]

\par\smallskip
For each $x$ in the projection of $\Omega$ onto
the real axis, the set
\[
I_x=\{y\in\mathbb R:x+iy\in\Omega\}
\]
is a nonempty open interval, since $\Omega$ is
convex in the vertical direction.
The functions $V_1(x,\cdot)$, $V_2(x,\cdot)$,
and $V_t(x,\cdot)$ are therefore strictly
increasing on $I_x$.

\par\smallskip
The mapping $W_t\circ\varphi^{-1}$ is univalent:
it preserves the real part and its imaginary
part is strictly increasing along each vertical
fiber of $\Omega$. Hence $W_t$ is univalent.
Moreover, by the chain rule,
\[
J_{W_t}(z)=
\frac{\partial V_t}{\partial y}(\varphi(z))
|\varphi'(z)|^2>0,
\]
so that $W_t$ is orientation-preserving.

\par\smallskip
To prove that $W_t(\D)$ is convex, observe first
that, by continuity and strict monotonicity,
$V_1(x,I_x)$, $V_2(x,I_x)$, and $V_t(x,I_x)$
are open intervals.
Since the functions $V_j(x,\cdot)$, $j=1,2$,
are increasing on the same interval $I_x$,
their lower and upper endpoints are approached
as $y$ tends to the lower and upper endpoints
of $I_x$, respectively.
Thus, the endpoints of $V_t(x,I_x)$ are the
corresponding convex combinations of those of
$V_1(x,I_x)$ and $V_2(x,I_x)$, with the usual
interpretation for infinite endpoints.
It follows that
\[
V_t(x,I_x)
=
(1-t)V_1(x,I_x)+tV_2(x,I_x).
\]

\par\smallskip
Writing $C_j=W_j(\D)$, $j=1,2$,
we have, for each $x$ in the projection of $\Omega$
onto the real axis,
\[
C_j\cap(x+i\R)=x+iV_j(x,I_x),\qquad j=1,2,
\]
and
\[
W_t(\D)\cap(x+i\R)=x+iV_t(x,I_x).
\]
Therefore, a point $w=x+iv$
belongs to $W_t(\D)$ if and only if
$v=(1-t)v_1+tv_2$ for some
$v_j\in V_j(x,I_x)$, $j=1,2$.
Setting $w_j=x+iv_j\in C_j$, we obtain
$w=(1-t)w_1+tw_2$, with
$\operatorname{Re}w_1=\operatorname{Re}w_2=x$.
Thus,
\begin{equation}\label{eq:common-shear-image}
\begin{aligned}
W_t(\D)=
\{&(1-t)w_1+tw_2:
w_1\in C_1,\ w_2\in C_2,\
\operatorname{Re}w_1=\operatorname{Re}w_2\}.
\end{aligned}
\end{equation}

\par\smallskip
Since $C_1$ and $C_2$ are convex, the set
\[
E=\{(w_1,w_2)\in C_1\times C_2:
\operatorname{Re}w_1=\operatorname{Re}w_2\}
\]
is convex, being the intersection of the convex
set $C_1\times C_2$ with the convex set
$
\{(w_1,w_2)\in\C^2:
\operatorname{Re}w_1=\operatorname{Re}w_2\}$.
By \eqref{eq:common-shear-image}, $W_t(\D)$
is the image of $E$ under the linear mapping
$(w_1,w_2)\mapsto(1-t)w_1+tw_2$ and is therefore
convex.

\par\smallskip
Hence, the harmonic mapping
\[
f_t=e^{i\alpha}W_t=(1-t)f_1+tf_2
\]
is univalent, orientation-preserving, and maps
$\D$ onto a convex domain.
Furthermore, $f_t$ satisfies the normalization
conditions of $\mathcal K_H^0$, and its analytic
and co-analytic parts satisfy
\[
(1-t)(h_1+\varepsilon g_1)
+t(h_2+\varepsilon g_2)=\Phi.
\]
Thus $f_t\in\mathcal K_{\Phi,\varepsilon}$.
The cases $t=0$ and $t=1$ are immediate.
\end{pf}

\par\smallskip
We next investigate the corresponding families
within $\mathcal F^R$.
The convexity of $\mathcal K_{\Phi,\varepsilon}$
does not directly yield the convexity of its
subfamily $\mathcal R_{\Phi,\varepsilon}$.
Nevertheless, the latter retains an important
topological property, as the following theorem
shows.
The key ingredient in its proof is a parametrization
of the mappings in $\mathcal R_{\Phi,\varepsilon}$
by means of a convex subset of $\mathbb R^2$.

\begin{thm}\label{thm:shear-fibres}
If $\mathcal R_{\Phi,\varepsilon}$ is nonempty,
then it is path-connected in the topology of
locally uniform convergence in $\D$.

\par\smallskip
Moreover, if
\begin{equation}\label{eq:special-common-shear}
\Phi'(z)=
\frac{1}{(1+\lambda\eta z)
(1+\overline\lambda\eta z)},
\qquad z\in\D,
\end{equation}
for some $\lambda,\eta\in\partial\D$ satisfying
$\varepsilon=\overline\eta^{\,2}$, then
$\mathcal R_{\Phi,\varepsilon}
=
\mathcal K_{\Phi,\varepsilon}.$ In particular, in this case
$\mathcal R_{\Phi,\varepsilon}$ is convex.
\end{thm}

\begin{pf}
We first establish the second assertion.
Suppose that $\Phi'$ is of the form
\eqref{eq:special-common-shear} and let
$f=h+\overline g\in\mathcal K_{\Phi,\varepsilon}$.
Since $\varepsilon=\overline\eta^{\,2}$, we have
\[
h'(z)+\overline\eta^{\,2}g'(z)=\frac{1}{(1+\lambda\eta z)(1+\overline\lambda\eta z)}.
\]
By \eqref{eq-F}, this implies that $f\in\mathcal F^R$.
Hence $\mathcal K_{\Phi,\varepsilon}\subset\mathcal R_{\Phi,\varepsilon}$.
The reverse inclusion follows from $\mathcal F^R\subset\mathcal K_H^0$.
Thus $\mathcal R_{\Phi,\varepsilon}=\mathcal K_{\Phi,\varepsilon}$,
and Lemma~\ref{lem:common-shear} shows that this family is convex.

\par\smallskip
We now turn to the proof of path-connectedness.
We first consider the case $\varepsilon=1$ and set $Q=\Phi'$.
In view of the preceding argument, we may assume that $Q$ is not of the form
\begin{equation}\label{eq:exceptional-Q}
Q(z)=\frac{1}{1+bz+z^2}
\end{equation}
for any $b\in[-2,2]$.

\par\smallskip
The idea of the proof is to represent $\mathcal R_{\Phi,1}$
as the continuous image of a nonempty convex subset of $\mathbb R^2$.
Such an image is path-connected. We first describe the mappings in
$\mathcal R_{\Phi,1}$ in terms of two parameters $(\eta,a)$ and
characterize the admissible pairs by the positivity of the Jacobian
of the corresponding harmonic mapping. We then introduce new parameters
$(x,y)$ in which the positivity condition becomes a family of affine
inequalities defining a convex set. The key step is to show that the
remaining restriction on the parameters, which is not a convex
constraint in the new coordinates, is automatically satisfied on this set.

\par\smallskip
Let $F=H+\overline G\in\mathcal R_{\Phi,1}$.
By \eqref{eq-F}, there exist $\eta,\lambda\in\partial\D$ such that,
on setting $a=\operatorname{Re}\lambda$ and
\begin{equation}\label{eq-A}
A(z)=\frac{1}{1+2a\eta z+\eta^2z^2},
\end{equation}
we have
\begin{equation}\label{eq-formulas}
H'+G'=Q \quad\text{and}\quad H'+\overline\eta^{\,2}G'=A.
\end{equation}
Notice that $\eta^2\ne1$, since otherwise $Q=A$ would be of the form
\eqref{eq:exceptional-Q}. We may assume without loss of generality that
$\operatorname{Im}\eta>0$, since replacing $(\eta,a)$ by $(-\eta,-a)$
leaves both $\overline\eta^{\,2}$ and $A$ unchanged and hence does not
alter the system \eqref{eq-formulas}.
Solving these equations for $H'$ and $G'$ gives
\begin{equation}\label{eq:fibre-reconstruction}
H'=\frac{Q-\eta^2 A}{1-\eta^2},\qquad G'=\frac{\eta^2(A-Q)}{1-\eta^2}.
\end{equation}

\par\smallskip
Conversely, given $\eta\in\partial\D$ with $\operatorname{Im}\eta>0$
and $a\in[-1,1]$, the formulas in \eqref{eq:fibre-reconstruction},
together with the conditions $H(0)=G(0)=0$, uniquely determine a harmonic
mapping $F=H+\overline G$ in $\D$ satisfying \eqref{eq-formulas}, since
$Q$ and $A$ are holomorphic in $\D$. Moreover, $Q(0)=A(0)=1$ implies
that $H'(0)=1$ and $G'(0)=0$.
 The first identity in \eqref{eq-formulas},
together with $\Phi(0)=0$, ensures that $H+G=\Phi$, while the second
provides the analytic shear required for membership in $\mathcal F^R$.
However, to conclude that $F\in\mathcal F^R$, we must also ensure that
$F$ is orientation-preserving in $\D$. We therefore seek a condition on
$\eta$ and $a$ that guarantees the positivity of its Jacobian.

\par\smallskip
A direct computation yields
\[
J_F=\frac{|Q-\eta^2 A|^2-|A-Q|^2}{|1-\eta^2|^2}=\frac{2|A|^2}{|1-\eta^2|^2}\operatorname{Re}\left((1-\overline\eta^{\,2})\frac{Q}{A}\right).
\]
Thus $J_F>0$ in $\D$ if and only if
\begin{equation}\label{eq:fibre-positive}
\operatorname{Re}\left((1-\overline\eta^{\,2})\frac{Q(z)}{A(z)}\right)>0,\qquad z\in\D.
\end{equation}
In particular, this condition is necessary for $F$ to belong to
$\mathcal R_{\Phi,1}$. We now show that it is also sufficient.

\par\smallskip
Suppose that \eqref{eq:fibre-positive} holds, so that $F$ is normalized,
locally univalent, and orientation-preserving. Consider the inverse
rotation $f(z)=\eta F(\overline\eta z)$, and write $f=h+\overline g$.
Then $h(z)=\eta H(\overline\eta z)$ and
$g(z)=\overline\eta G(\overline\eta z)$, so that
\[
h'(z)+g'(z)=H'(\overline\eta z)+\overline\eta^{\,2}G'(\overline\eta z)=A(\overline\eta z)=\frac{1}{1+2az+z^2}.
\]
Since $a\in[-1,1]$, we can choose $\lambda\in\partial\D$ such that
$a=\operatorname{Re}\lambda$. The mapping $f$ inherits the normalization
and the positivity of the Jacobian from $F$. Consequently, its dilatation
fixes the origin and has modulus less than one in $\D$.
Hence Theorem~\ref{thm-FHM} implies that $f\in\mathcal F$.
Since $F=f_\eta$, we conclude that $F\in\mathcal F^R$.
Together with the identity $H+G=\Phi$ established above, this gives
$F\in\mathcal R_{\Phi,1}$.

\par\smallskip
We have thus shown that, for $\eta\in\partial\D$ with
$\operatorname{Im}\eta>0$ and $a\in[-1,1]$, condition
\eqref{eq:fibre-positive} is necessary and sufficient for the harmonic
mapping $F=H+\overline G$ determined by \eqref{eq:fibre-reconstruction}
and the conditions $H(0)=G(0)=0$ to belong to $\mathcal R_{\Phi,1}$.

\par\smallskip
We now introduce a change of parameters that allows us to express
condition \eqref{eq:fibre-positive} as a family of affine inequalities.
Write $\eta=u+iv$, where $u,v\in\mathbb R$, $u^2+v^2=1$, and $v>0$,
and set
\[
x=\frac{u}{v}\quad\text{and}\quad y=\frac{a}{v}.
\]
Using $1-\overline\eta^{\,2}=\overline\eta(\eta-\overline\eta)=2iv\overline\eta$,
we obtain
\[
\frac{1-\overline\eta^{\,2}}{A(z)}=2iv\overline\eta(1+2a\eta z+\eta^2z^2)=2v^2D_{x,y}(z),
\]
where $D_{x,y}(z)=1-z^2+i(1+z^2)x+2izy$.
Since $v>0$, condition \eqref{eq:fibre-positive} is equivalent to
$\operatorname{Re}(D_{x,y}(z)Q(z))>0$ for all $z\in\D$.
Consider the set
\begin{equation}\label{eq:PQ}
P_Q=\{(x,y)\in\mathbb R^2:\operatorname{Re}(D_{x,y}(z)Q(z))>0\text{ for all }z\in\D\}.
\end{equation}
Since $D_{x,y}$ depends affinely on $x$ and $y$, if $(x_1,y_1),(x_2,y_2)\in P_Q$ and $t\in[0,1]$, then
\begin{align*}
\operatorname{Re}&\bigl(D_{(1-t)x_1+tx_2,\,(1-t)y_1+ty_2}(z)Q(z)\bigr)\\&=(1-t)\operatorname{Re}(D_{x_1,y_1}(z)Q(z))+t\operatorname{Re}(D_{x_2,y_2}(z)Q(z))>0
\end{align*}
for all $z\in\D$. Thus $P_Q$ is convex.

\par\smallskip
Since $u^2+v^2=1$, we have $1+x^2=1/v^2$, so the restriction $|a|\le1$
translates into $y^2\le1+x^2$. The set of points satisfying this inequality
is not convex, and imposing it as an additional restriction on $P_Q$
could destroy its convexity. The crucial observation is that this
restriction is automatically satisfied by every point of $P_Q$.
More precisely, we claim that
$y^2\le1+x^2$ for all  $(x,y)\in P_Q$.

\par\smallskip
Indeed, the polynomial $D_{x,y}$ has no zeros
in $\D$, since
$\operatorname{Re}(D_{x,y}Q)>0$ in $\D$.
On the other hand, its constant and leading
coefficients are $1+ix$ and $-1+ix$, respectively.
Thus the product of its two zeros, counted with
multiplicity, has modulus one.
Since neither zero lies in $\D$, both must lie
on $\partial\D$.
If $e^{i\theta}$ is one of these zeros, then
\[
0=e^{-i\theta}D_{x,y}(e^{i\theta})=2i(-\sin\theta+x\cos\theta+y).
\]
It follows that
$y=\sin\theta-x\cos\theta$ and, by the
Cauchy--Schwarz inequality applied to the vectors $(1,-x)$ and $(\sin\theta,\cos\theta)$, we get $y^2\le1+x^2$,
as claimed.

\par\smallskip
We now invert the change of parameters. Since $u=xv$, $u^2+v^2=1$,
and $v>0$, we have $v=1/\sqrt{1+x^2}$. Thus, for each $(x,y)\in P_Q$,
we set
\[
\eta=\frac{x+i}{\sqrt{1+x^2}}\quad\text{and}\quad a=\frac{y}{\sqrt{1+x^2}}.
\]
Clearly, $|\eta|=1$ and $\operatorname{Im}\eta>0$. The inequality
$y^2\le1+x^2$ established above ensures that $|a|\le1$.
By the definition of $P_Q$ and the equivalence established above,
condition \eqref{eq:fibre-positive} is satisfied. Therefore, by the
necessary and sufficient condition proved earlier, the harmonic mapping
$F_{x,y}$ determined by \eqref{eq:fibre-reconstruction} and the conditions
$H(0)=G(0)=0$ belongs to $\mathcal R_{\Phi,1}$.

\par\smallskip
Conversely, every mapping in $\mathcal R_{\Phi,1}$ is obtained in this way.
Indeed, starting with the parameters $\eta$ and $a$ associated with such
a mapping, with $\operatorname{Im}\eta>0$, the change of parameters yields
a point $(x,y)\in P_Q$. Its inverse recovers the original parameters
$\eta$ and $a$ and hence the original mapping. We have thus obtained a
surjective mapping
\[
P_Q\longrightarrow\mathcal R_{\Phi,1},\qquad (x,y)\longmapsto F_{x,y}.
\]

\par\smallskip
It remains to show that this mapping is continuous in the topology of
locally uniform convergence in $\D$. Suppose that $(x_n,y_n)\to(x,y)$
in $P_Q$. Then the corresponding parameters $\eta_n$ and $a_n$ converge
to $\eta$ and $a$, respectively, with $\eta^2\ne1$. It follows that
\[
A_n(z)=\frac{1}{1+2a_n\eta_n z+\eta_n^2z^2}
\]
converges to $A$ locally uniformly in $\D$. Writing
$F_{x_n,y_n}=H_n+\overline{G_n}$ and $F_{x,y}=H+\overline G$, we deduce
from \eqref{eq:fibre-reconstruction} that $H_n'\to H'$ and $G_n'\to G'$
locally uniformly in $\D$. Integration, together with the normalization
at the origin, then yields $F_{x_n,y_n}\to F_{x,y}$ locally uniformly in $\D$.

\par\smallskip
Since $\mathcal R_{\Phi,1}$ is nonempty by hypothesis and the above
parametrization is surjective, $P_Q$ is nonempty. Being the continuous
image of a nonempty convex set, $\mathcal R_{\Phi,1}$ is path-connected.

\par\smallskip
Finally, consider an arbitrary $\varepsilon\in\partial\D$.
Choose $\eta\in\partial\D$ such that $\eta^2=\varepsilon$ and set
$\Psi(z)=\overline\eta\Phi(\eta z)$. We claim that the normalized rotation
$F\mapsto F_\eta$ maps $\mathcal R_{\Phi,\varepsilon}$ onto $\mathcal R_{\Psi,1}$.
Indeed, if $F=H+\overline G\in\mathcal R_{\Phi,\varepsilon}$, then
$F_\eta\in\mathcal F^R$ and
\[
H_\eta(z)+G_\eta(z)=\overline\eta(H(\eta z)+\varepsilon G(\eta z))=\Psi(z).
\]
Conversely, the inverse rotation $F\mapsto F_{\overline\eta}$ sends every
member of $\mathcal R_{\Psi,1}$ into $\mathcal R_{\Phi,\varepsilon}$.
Since both rotations are continuous in the topology of locally uniform
convergence, the families $\mathcal R_{\Phi,\varepsilon}$ and
$\mathcal R_{\Psi,1}$ are homeomorphic. The result now follows from the
case $\varepsilon=1$.
\end{pf}

\par\smallskip
The preceding theorem reveals a further structural
property of the distinguished family $\mathcal F^R$:
prescribing an analytic shear does not destroy
path-connectedness.
Combined with the fact that the analytic shear
determines one real component of the harmonic
mapping, this leads to a stronger conclusion
concerning the sets of values attained at
individual points of $\D$.

\begin{cor}\label{cor:pointwise-shear}
Let $\mathcal R_{\Phi,\varepsilon}$ be nonempty.
Then, for each $z_0\in\D$, the set
\[
\{F(z_0):F\in\mathcal R_{\Phi,\varepsilon}\}
\]
is a compact line segment, possibly reduced to
a single point.
In particular, given
$F_1,F_2\in\mathcal R_{\Phi,\varepsilon}$ and
$t\in[0,1]$, there exists
$F\in\mathcal R_{\Phi,\varepsilon}$ such that $F(z_0)=(1-t)F_1(z_0)+tF_2(z_0).$
\end{cor}

\begin{pf}
Write $\varepsilon=e^{2i\alpha}$.
For every
$F=H+\overline G\in\mathcal R_{\Phi,\varepsilon}$,
we have
\[
\operatorname{Re}(e^{-i\alpha}F(z_0))
=
\operatorname{Re}(e^{-i\alpha}\Phi(z_0)).
\]
Thus the values $e^{-i\alpha}F(z_0)$ lie on
a fixed vertical line.

\par\smallskip
By Theorem~\ref{thm:shear-fibres}, the family
$\mathcal R_{\Phi,\varepsilon}$ is path-connected.
Moreover, since locally uniform convergence of
normalized harmonic mappings implies locally
uniform convergence of their analytic and
co-analytic parts, the condition
$H+\varepsilon G=\Phi$ is preserved under
locally uniform convergence.
Hence $\mathcal R_{\Phi,\varepsilon}$ is a
closed subset of the compact family
$\mathcal F^R$, and is therefore compact.

\par\smallskip
Since evaluation at $z_0$ is continuous in the
topology of locally uniform convergence, the set $
\{e^{-i\alpha}F(z_0):
F\in\mathcal R_{\Phi,\varepsilon}\}$
is a nonempty compact connected subset of a
vertical line.
It is therefore a closed line segment, possibly
reduced to a single point.
The conclusion follows by multiplication by
$e^{i\alpha}$.
\end{pf}

\section{Reduction of the growth problem}
\label{sec-F0}

In this section, we apply the structural results
established in Section~\ref{sec-structure} to the
growth problem for the class $\mathcal K_H^0$.
Our aim is to show that both the upper and the
lower growth bounds for this class can be determined
by restricting our attention to the much smaller
family $\mathcal F_0$.

\par\smallskip
Given a nonempty compact family $\mathcal A$
of mappings in $\mathcal K_H^0$ and $0<r<1$,
we set
\[
M(\mathcal A,r)
=
\max_{f\in\mathcal A}\left(\max_{|z|=r}|f(z)|\right)
\]
and
\[
m(\mathcal A,r)
=
\min_{f\in\mathcal A}\left(\min_{|z|=r}|f(z)|\right).
\]
By compactness, these extrema are attained.
Moreover, since every mapping in $\mathcal A$
is univalent and vanishes at the origin,
$m(\mathcal A,r)>0$.

\subsection{Reduction to rotational dilatations}

We first examine the effect of restricting the
dilatations of mappings in the distinguished
families introduced in Section~\ref{sec-family}
to rotations of the unit disk.

\par\smallskip
Since normalized rotations preserve the maximum
and the minimum of the modulus of a mapping on
each circle $|z|=r$, we have
\[
M(\mathcal F^R,r)=M(\mathcal F,r)
\quad\text{and}\quad
m(\mathcal F^R,r)=m(\mathcal F,r).
\]
Similarly,
\[
M(\mathcal F_0^R,r)=M(\mathcal F_0,r)
\quad\text{and}\quad
m(\mathcal F_0^R,r)=m(\mathcal F_0,r).
\]
Taking into account the inclusions
\eqref{eq-inclusions}, we obtain
\[
M(\mathcal F_0,r)
=M(\mathcal F_0^R,r)\leq M(\mathcal F^R,r)
=M(\mathcal F,r)\leq M(\mathcal K_H^0,r)
\]
and
\[
m(\mathcal K_H^0,r)
\leq m(\mathcal F,r)
=m(\mathcal F^R,r)\leq m(\mathcal F_0^R,r)
=m(\mathcal F_0,r).
\]

\par\smallskip
Moreover, Corollary~\ref{cor:pointwise-F0} shows
that the passage from $\mathcal F$ to
$\mathcal F_0$ does not alter the set of values
attained at any fixed point of $\D$.
Hence, for every $0<r<1$, we have
\begin{equation}\label{eq-growth-F-F0}
\begin{aligned}
M(\mathcal F_0,r)
&=M(\mathcal F,r)
=M(\mathcal F^R,r)
=M(\mathcal F_0^R,r),\\
m(\mathcal F_0,r)
&=m(\mathcal F,r)
=m(\mathcal F^R,r)
=m(\mathcal F_0^R,r).
\end{aligned}
\end{equation}

Thus, within the distinguished families, restricting
the dilatations to rotations of the unit disk
preserves both extremal growth bounds.
It remains to show that these bounds also coincide
with those of the full class $\mathcal K_H^0$.
This is the purpose of the next subsection.

\subsection{Reduction to the family $\mathcal F_0$}

We are now in a position to establish the main
consequence of the structural results of
Section~\ref{sec-structure} for the growth problem.
Although $\mathcal F_0$ is a proper subclass of
$\mathcal K_H^0$, both families have the same
upper and lower growth bounds.

\begin{thm}\label{thm-upper}
For every $0<r<1$, the following equalities hold:
\begin{itemize}
\item[(i)]
$M(\mathcal K_H^0,r)=M(\mathcal F_0,r)$;
\item[(ii)]
$m(\mathcal K_H^0,r)=m(\mathcal F_0,r)$.
\end{itemize}
\end{thm}

\begin{pf}
Fix $0<r<1$.

\par\smallskip
\noindent
\emph{Proof of {\rm (i)}.}
By compactness, there exist
$f=h+\overline g\in\mathcal K_H^0$ and
$z_0\in\D$, with $|z_0|=r$, such that
\[
|f(z_0)|=M(\mathcal K_H^0,r).
\]
Write $f(z_0)=Re^{i\alpha}$, where
$R=M(\mathcal K_H^0,r)>0$.

\par\smallskip
By Theorem~\ref{thm-main1}, there exists a mapping
$F=H+\overline G\in\mathcal F^R$ such that
\[
H+e^{2i\alpha}G=h+e^{2i\alpha}g.
\]
Taking real parts after multiplication by
$e^{-i\alpha}$, we obtain
\[
\operatorname{Re}(e^{-i\alpha}F(z))
=
\operatorname{Re}(e^{-i\alpha}f(z)),
\qquad z\in\D.
\]
In particular, $
\operatorname{Re}(e^{-i\alpha}F(z_0))
=
\operatorname{Re}(e^{-i\alpha}f(z_0))
=R$
and therefore,
\[
M(\mathcal K_H^0,r)
=\operatorname{Re}(e^{-i\alpha}F(z_0))
\leq |F(z_0)|\leq M(\mathcal F^R,r)\leq M(\mathcal K_H^0,r).
\]
Hence $M(\mathcal K_H^0,r)=M(\mathcal F^R,r)$,
and the desired equality follows from
\eqref{eq-growth-F-F0}.

\par\medskip
\noindent
\emph{Proof of \rm{(ii)}.}

As before, there exist
$f=h+\overline g\in\mathcal K_H^0$ and
$z_0\in\D$, with $|z_0|=r$, such that
\[
|f(z_0)|=m(\mathcal K_H^0,r).
\]
Write $f(z_0)=de^{i\alpha}$, where
$d=m(\mathcal K_H^0,r)>0$.

\par\smallskip
For each $\theta\in\mathbb R$,
Theorem~\ref{thm-main1} provides a mapping
$F_\theta=H_\theta+\overline{G_\theta}
\in\mathcal F^R$ such that
\begin{equation}\label{eq:extremal-shear}
H_\theta+e^{2i\theta}G_\theta
=h+e^{2i\theta}g.
\end{equation}
Taking real parts after multiplication by
$e^{-i\theta}$, we obtain
\[
\operatorname{Re}(e^{-i\theta}F_\theta(z))
=
\operatorname{Re}(e^{-i\theta}f(z)),
\qquad z\in\D.
\]
In particular, there exists $b_\theta\in\mathbb R$
such that
\begin{equation}\label{eq:extremal-displacement}
F_\theta(z_0)-f(z_0)=ie^{i\theta}b_\theta.
\end{equation}

\par\smallskip
Since $f$ and $F_\theta$ have a common analytic
shear, Lemma~\ref{lem:common-shear} implies
\[
(1-t)f+tF_\theta\in\mathcal K_H^0,
\qquad t\in[0,1].
\]
By the extremal property of $f$ at $z_0$,
it follows that
\[
|(1-t)f(z_0)+tF_\theta(z_0)|^2
\geq d^2,
\qquad t\in[0,1].
\]
In view of \eqref{eq:extremal-displacement},
this inequality can be written as
\[
|de^{i\alpha}+tie^{i\theta}b_\theta|^2
\geq d^2.
\]
Expanding the left-hand side in the previous inequality, we obtain
\[
-2tdb_\theta\sin(\theta-\alpha)
+t^2b_\theta^2\geq0.
\]
Dividing by $t>0$ and letting $t\to0^+$ yields
$
-2db_\theta\sin(\theta-\alpha)\geq0.
$
Since $d>0$, we conclude that
\begin{equation}\label{eq:extremal-sign}
b_\theta\sin(\theta-\alpha)\leq0.
\end{equation}

\par\smallskip
We now consider the two sequences of mappings
\[
F_{\alpha-1/n}
\quad\text{and}\quad
F_{\alpha+1/n},
\qquad n\geq1.
\]
By \eqref{eq:extremal-sign}, we have
$b_{\alpha-1/n}\geq0
\quad\text{and}\quad
b_{\alpha+1/n}\leq0.$

\par\smallskip
Since $\mathcal F^R$ is compact in the topology
of locally uniform convergence in $\D$, these
sequences have subsequences converging locally
uniformly to mappings
\[
F^-=H^-+\overline{G^-}\in\mathcal F^R
\quad\text{and}\quad
F^+=H^++\overline{G^+}\in\mathcal F^R,
\]
respectively.

\par\smallskip
Locally uniform convergence of normalized
harmonic mappings implies locally uniform
convergence of their analytic and co-analytic
parts.
Thus, passing to the limit in
\eqref{eq:extremal-shear}, we obtain
\[
H^-+e^{2i\alpha}G^-
=
H^++e^{2i\alpha}G^+
=
h+e^{2i\alpha}g.
\]
Setting $\varepsilon=e^{2i\alpha}$ and
$\Phi=h+\varepsilon g$, we conclude that
$
F^-,F^+\in\mathcal R_{\Phi,\varepsilon}.
$
Moreover, passing to the limit in
\eqref{eq:extremal-displacement} along the
corresponding subsequences, we get
\[
F^-(z_0)=f(z_0)+ie^{i\alpha}b^-
\quad 
\text{and}\quad
F^+(z_0)=f(z_0)+ie^{i\alpha}b^+,
\]
where $b^-\geq0$ and $b^+\leq0$.

\par\smallskip
Therefore, $f(z_0)$ belongs to the line
segment joining $F^-(z_0)$ and $F^+(z_0)$.
By Corollary~\ref{cor:pointwise-shear}, there
exists a mapping
$F\in\mathcal R_{\Phi,\varepsilon}$ such that $F(z_0)=f(z_0).$
Since $\mathcal R_{\Phi,\varepsilon}
\subset\mathcal F^R$, it follows that
\[
\begin{aligned}
m(\mathcal F^R,r)
&\leq |F(z_0)|=|f(z_0)|=m(\mathcal K_H^0,r).
\end{aligned}
\]
The reverse inequality follows from the inclusion
$\mathcal F^R\subset\mathcal K_H^0$.
Hence $m(\mathcal K_H^0,r)=m(\mathcal F^R,r)$,
and \eqref{eq-growth-F-F0} yields the desired
equality.
\end{pf}

\par\smallskip
By virtue of Theorem~\ref{thm-upper}, in order to
determine the upper and lower growth bounds for
$\mathcal K_H^0$, it suffices to find those for
$\mathcal F_0$.
Since the mappings in this family depend on only
two unimodular parameters, we have thus reduced
the original question to a finite-dimensional
extremal problem.

\par\smallskip
{\sc Remark 2.}
For $0<r\leq\sqrt{2}-1$, the equality in
Theorem~\ref{thm-upper} (ii) admits a simpler
geometric proof based on supporting lines.
Indeed, in this range of radii, the domain
$f(\D_r)$ is convex for every
$f\in\mathcal K_H^0$, as observed in
Section~\ref{sec-auxiliary}. Here are the details.

\par\smallskip
Fix $0<r\leq\sqrt{2}-1$ and choose
$f=h+\overline g\in\mathcal K_H^0$ such that
\[
\min_{|z|=r}|f(z)|=m(\mathcal K_H^0,r).
\]

The domain $f(\D_r)$ is bounded, convex, and contains the origin. Hence, by Lemma~\ref{lem:support}
and the maximum principle for harmonic functions,
\[
m(\mathcal K_H^0,r)
=
\min_{|\xi|=1}
\left(\max_{|z|=r}\Re(\overline\xi f(z))\right).
\]
 
Let $\xi=e^{i\alpha}$ be a point at which
the minimum on the right-hand side is attained,
so that
\begin{equation}\label{eq:alpha}
m(\mathcal K_H^0,r)
=
\max_{|z|=r}\operatorname{Re}(e^{-i\alpha}f(z)).
\end{equation}

\par\smallskip
By Theorem~\ref{thm-main1}, there exists
$F=H+\overline G\in\mathcal F^R$ such that
$
H+e^{2i\alpha}G=h+e^{2i\alpha}g.
$
Therefore,
\[
\operatorname{Re}(e^{-i\alpha}F(z))
=
\operatorname{Re}(e^{-i\alpha}f(z)),
\qquad z\in\D.
\]
Since $F\in\mathcal K_H^0$, the domain
$F(\D_r)$ is also convex.
Applying Lemma~\ref{lem:support} to this domain
and using \eqref{eq:alpha}, we obtain
\[
\begin{aligned}
m(\mathcal F^R,r)
&\leq\min_{|z|=r}|F(z)|=\min_{|\xi|=1}\left(\max_{|z|=r}
\operatorname{Re}(\overline\xi F(z))\right)\\
&\leq\max_{|z|=r}
\operatorname{Re}(e^{-i\alpha}F(z))=\max_{|z|=r}
\operatorname{Re}(e^{-i\alpha}f(z))\\
&=m(\mathcal K_H^0,r).
\end{aligned}
\]
The reverse inequality follows from the inclusion
$\mathcal F^R\subset\mathcal K_H^0$, and hence
$m(\mathcal K_H^0,r)=m(\mathcal F^R,r)$.
The desired equality now follows from
\eqref{eq-growth-F-F0}.

\section{The extremal problem in $\mathcal F_0$}
\label{sec-final}

In view of Theorem~\ref{thm-upper}, the proof of
Theorem~\ref{thm-main} amounts to establishing
the equalities
\[
M(\mathcal F_0,r)=M_L(r)
\quad\text{and}\quad
m(\mathcal F_0,r)=m_L(r)
\]
for every $0<r<1$.
To this end, we first derive an explicit expression
for the mappings in $\mathcal F_0$ and then
reformulate the extremal problem in terms of
trigonometric interpolation.

\subsection{An explicit representation of mappings in $\mathcal F_0$}

Recall from \eqref{eq-system F0} that every mapping
$f=h+\overline g\in\mathcal F_0$ satisfies
\[
h'(z)+g'(z)
=\frac{1}{(1+\lambda z)(1+\overline\lambda z)}
\quad\text{and}\quad
g'(z)=\mu zh'(z),
\]
for some $\lambda,\mu\in\partial\D$.
Solving this system for $h'$ and $g'$, we obtain
\begin{equation}\label{eq-h y g}
\begin{aligned}
h'(z)
&=\frac{1}{(1+\lambda z)(1+\overline\lambda z)
(1+\mu z)},\\
g'(z)
&=\frac{\mu z}{(1+\lambda z)(1+\overline\lambda z)
(1+\mu z)}.
\end{aligned}
\end{equation}

\par\smallskip
We may assume that $\lambda$, $\overline\lambda$
and $\mu$ are pairwise distinct.
Indeed, the mappings corresponding to these
parameters form a dense subset of $\mathcal F_0$
in the topology of locally uniform convergence
in $\D$, by the continuous dependence on
$\lambda$ and $\mu$.
It therefore suffices to establish the desired
growth bounds under this assumption.

\par\smallskip
By partial fraction decomposition in
\eqref{eq-h y g} and integration, using the
normalization $h(0)=g(0)=0$, we obtain
\begin{equation}\label{eq-h}
h(z)=h_1\log(1+\lambda z)
+h_2\log(1+\overline\lambda z)
+h_3\log(1+\mu z)
\end{equation}
and
\begin{equation}\label{eq-g}
g(z)=g_1\log(1+\lambda z)
+g_2\log(1+\overline\lambda z)
+g_3\log(1+\mu z),
\end{equation}
where the logarithms are taken with $\log 1=0$
and the coefficients are given by
\[
\begin{aligned}
h_1&=\frac{\lambda}
{(\lambda-\overline\lambda)(\lambda-\mu)},\quad 
h_2=\frac{\overline\lambda}
{(\overline\lambda-\lambda)(\overline\lambda-\mu)},\\
h_3&=\frac{\mu}
{(\lambda-\mu)(\overline\lambda-\mu)}
=\frac{1}{\mu+\overline\mu-\lambda-\overline\lambda},
\end{aligned}
\]
and
\[
\begin{aligned}
g_1&=-\frac{\mu}{\lambda}h_1=-\overline{h_1},\quad
g_2=-\frac{\mu}{\overline\lambda}h_2=-\overline{h_2},\quad g_3=-h_3=-\overline{h_3}.
\end{aligned}
\]
Moreover, $h_1+h_2+h_3=0.$

\par\smallskip
Since $g_j=-\overline{h_j}$ for $j=1,2,3$,
the logarithmic terms in \eqref{eq-h} and
\eqref{eq-g} combine in such a way that only
their imaginary parts contribute to $f$.
More precisely, writing
\[
\log(1+w)=\log|1+w|+i\Arg(1+w),
\qquad w\in\D,
\]
where $\Arg$ denotes the principal argument,
we arrive at
\begin{equation}\label{eq-expression f}
f(z)=2ih_1\Arg(1+\lambda z)+2ih_2\Arg(1+\overline\lambda z) +2ih_3\Arg(1+\mu z).
\end{equation}
Thus, the values of $f$ can be expressed entirely
in terms of the arguments of three points in the
right half-plane.
\subsection{The angular function $A_r$ and its relation to $L$}

For a fixed $0<r<1$, consider the $2\pi$-periodic
function
\[
A_r(\sigma)=\Arg(1-re^{-i\sigma}),
\qquad \sigma\in\mathbb R.
\]
Writing the parameters $\lambda$ and $\mu$ in
\eqref{eq-expression f} as $\lambda=e^{i\alpha}$
and $\mu=e^{i\beta}$, and setting $z=re^{it}$,
we obtain
\begin{equation}\label{eq-expression f A}
f(re^{it})=2ih_1 A_r(\sigma_1)
+2ih_2 A_r(\sigma_2)
+2ih_3 A_r(\sigma_3),
\end{equation}
where
\begin{equation}\label{eq-sigma}
\sigma_1=\pi-\alpha-t,\quad
\sigma_2=\pi+\alpha-t,\quad
\sigma_3=\pi-\beta-t.
\end{equation}

\par\smallskip
The relevance of the function $A_r$ to our
extremal problem stems from the following
identities, which relate its first and second
derivatives to the mapping $L$ defined in
\eqref{eq-L}.

\begin{prop}\label{prop-angular}
For every $0<r<1$ and $\sigma\in\mathbb R$,
we have
\begin{equation}\label{eq-A_r}
A_r'(\sigma)=\operatorname{Re}
\frac{re^{i\sigma}}{1-re^{i\sigma}}
\quad\text{and}\quad
A_r''(\sigma)=-\operatorname{Im}
\frac{re^{i\sigma}}{(1-re^{i\sigma})^2}.
\end{equation}
Therefore, $L(re^{i\sigma})
=A_r'(\sigma)-iA_r''(\sigma)$ and 
\begin{equation}\label{eq-L and angular}
\begin{aligned}
|L(re^{i\sigma})|
&=\sqrt{(A_r'(\sigma))^2+(A_r''(\sigma))^2}.
\end{aligned}
\end{equation}
Furthermore, setting $D_r(\sigma)=|1-re^{i\sigma}|^2
=1-2r\cos\sigma+r^2,$
we can express the derivatives of $A_r$ as
\begin{equation}\label{eq-derivatives A}
A_r'(\sigma)=\frac{r(\cos\sigma-r)}{D_r(\sigma)}
\quad\text{and}\quad
A_r''(\sigma)=
-\frac{r(1-r^2)\sin\sigma}{D_r(\sigma)^2}.
\end{equation}
\end{prop}

\begin{pf}
Since
\[
A_r(\sigma)=\operatorname{Im}
\log(1-re^{-i\sigma}),
\]
differentiation gives
\[
A_r'(\sigma)
=\operatorname{Im}
\frac{ire^{-i\sigma}}{1-re^{-i\sigma}}
=\operatorname{Re}
\frac{re^{i\sigma}}{1-re^{i\sigma}}.
\]
Differentiating once more, we obtain
\[
A_r''(\sigma)
=\operatorname{Re}
\frac{ire^{i\sigma}}{(1-re^{i\sigma})^2}
=-\operatorname{Im}
\frac{re^{i\sigma}}{(1-re^{i\sigma})^2},
\]
which establishes \eqref{eq-A_r}.
The identities in \eqref{eq-L and angular}
now follow from \eqref{eq-L}, while those in
\eqref{eq-derivatives A} are obtained by
elementary algebraic manipulations.
\end{pf}

\subsection{Trigonometric interpolation}

In view of \eqref{eq-expression f A}, for each
$z=re^{it}$ we consider the trigonometric polynomial
\begin{equation}\label{eq-T}
T(\sigma)=c_0+p\cos\sigma+q\sin\sigma,
\qquad \sigma\in\mathbb R,
\end{equation}
with real coefficients $c_0$, $p$, and $q$,
satisfying the interpolation conditions
\begin{equation}\label{eq-interpolation}
T(\sigma_j)=A_r(\sigma_j),
\qquad j=1,2,3,
\end{equation}
where $\sigma_1$, $\sigma_2$, and $\sigma_3$
are given by \eqref{eq-sigma}.

\par\smallskip
Since the parameters $\lambda$, $\overline\lambda$,
and $\mu$ are pairwise distinct, so are the
interpolation nodes modulo $2\pi$.
The existence and uniqueness of $T$ follow from
the fact that a nonzero trigonometric polynomial
of degree at most one has at most two distinct
zeros modulo $2\pi$.
Indeed, if
\[
c_0+p\cos\sigma_j+q\sin\sigma_j=0,
\qquad j=1,2,3,
\]
with $(p,q)\neq(0,0)$, then the three distinct
points $(\cos\sigma_j,\sin\sigma_j)$ would lie
on the line $px+qy=-c_0$, which is impossible.
Thus, the linear system \eqref{eq-interpolation}
is nonsingular.

\par\smallskip
Note that, for fixed $r$, $\lambda$, and $\mu$,
the interpolation nodes depend on $t$, and hence
so do the coefficients of $T$.
The following lemma expresses the value of
$f(re^{it})$ in terms of these coefficients.

\begin{lem}\label{lem-interpolation}
Let $f\in\mathcal F_0$ be associated with parameters
$\lambda$ and $\mu$ such that $\lambda$,
$\overline\lambda$, and $\mu$ are pairwise distinct,
and let $T$ be the trigonometric polynomial
satisfying \eqref{eq-T} and \eqref{eq-interpolation}.
Then
\[
f(re^{it})=e^{it}(q-ip).
\]
In particular,
\begin{equation}\label{eq-modulus-interpolation}
|f(re^{it})|=\sqrt{p^2+q^2}.
\end{equation}
\end{lem}

\begin{pf}
By \eqref{eq-expression f A} and the interpolation
conditions $T(\sigma_j)=A_r(\sigma_j)$, $j=1,2,3$,
we have
\[
\begin{aligned}
f(re^{it})
&=2i\sum_{j=1}^3 h_jT(\sigma_j)=2ic_0\sum_{j=1}^3 h_j
+2ip\sum_{j=1}^3 h_j\cos\sigma_j\\
&\qquad
+2iq\sum_{j=1}^3 h_j\sin\sigma_j.
\end{aligned}
\]
Since $h_1+h_2+h_3=0$, the proof will follow
if we show that
\begin{equation}\label{eq-real}
2i\sum_{j=1}^3 h_j\cos\sigma_j=-ie^{it} \quad\text{and}\quad
2i\sum_{j=1}^3 h_j\sin\sigma_j=e^{it}.
\end{equation}

\par\smallskip
Recall from \eqref{eq-sigma} that $e^{i\sigma_1}=-\overline\lambda e^{-it}$, $e^{i\sigma_2}=-\lambda e^{-it}$, and $e^{i\sigma_3}=-\overline\mu e^{-it}$.
Therefore,
\[
2i\sum_{j=1}^3 h_je^{i\sigma_j}
=\mathcal A e^{-it}
\quad\text{and}\quad
2i\sum_{j=1}^3 h_je^{-i\sigma_j}
=\mathcal B e^{it},
\]
where, using the explicit expressions for the
coefficients $h_j$, we obtain
\[
\mathcal A
=-2i(\overline\lambda h_1+\lambda h_2
+\overline\mu h_3)=0
\]
and
\[
\mathcal B
=-2i(\lambda h_1+\overline\lambda h_2
+\mu h_3)=-2i.
\]
Hence,
\[
\begin{aligned}
2i\sum_{j=1}^3 h_j\cos\sigma_j
&=\frac{\mathcal A e^{-it}+\mathcal B e^{it}}{2}
=-ie^{it},\\
2i\sum_{j=1}^3 h_j\sin\sigma_j
&=\frac{\mathcal A e^{-it}-\mathcal B e^{it}}{2i}
=e^{it},
\end{aligned}
\]
which establishes \eqref{eq-real} and completes the proof.
\end{pf}

\par\smallskip
In view of \eqref{eq-modulus-interpolation} and
the density argument at the beginning of this
section, the desired growth bounds for
$\mathcal F_0$ will follow if we establish
\begin{equation}\label{eq-interpolation-bounds}
m_L(r)\leq\sqrt{p^2+q^2}\leq M_L(r)
\end{equation}
for every trigonometric polynomial of the form
\eqref{eq-T} interpolating $A_r$ at three
distinct points modulo $2\pi$.
The upper and lower bounds in
\eqref{eq-interpolation-bounds} will be proved
separately in the next two sections.

\section{The sharp upper growth bound}
\label{sec-upper-bound}

We first establish the upper bound in
\eqref{eq-interpolation-bounds}.
The proof of the following lemma relies on the
introduction of an auxiliary function, in the
spirit of P\'olya and Szeg\"o \cite{PS}.

\begin{lem}\label{lem-upper-interpolation}
Let $0<r<1$ and let
$T(\sigma)=c_0+p\cos\sigma+q\sin\sigma$
be a trigonometric polynomial with real coefficients
that interpolates $A_r$ at three distinct points
modulo $2\pi$. Then
\[
\sqrt{p^2+q^2}
\leq
\max_{\sigma\in\mathbb R}
\sqrt{A_r'(\sigma)^2+A_r''(\sigma)^2}
=M_L(r).
\]
\end{lem}

\begin{pf}
Set $\rho=\sqrt{p^2+q^2}$.
If $\rho=0$, there is nothing to prove.
Otherwise, we can write
\[
T(\sigma)=c_0+\rho\sin(\sigma-\alpha_0),
\]
where $\alpha_0\in[0,2\pi)$ satisfies
$\cos\alpha_0=q/\rho$ and
$\sin\alpha_0=-p/\rho$.
In particular,
\[
T'(\sigma)=\rho\cos(\sigma-\alpha_0)
\quad\text{and}\quad
T''(\sigma)=-\rho\sin(\sigma-\alpha_0).
\]

\par\smallskip
By periodicity, we may assume that the interpolation
nodes satisfy
$\sigma_1<\sigma_2<\sigma_3<\sigma_1+2\pi$.
Since $A_r-T$ vanishes at $\sigma_1$, $\sigma_2$,
$\sigma_3$, and $\sigma_1+2\pi$, Rolle's theorem
ensures the existence of points
\[
x_1\in(\sigma_1,\sigma_2),\quad
x_2\in(\sigma_2,\sigma_3),\quad
x_3\in(\sigma_3,\sigma_1+2\pi)
\]
such that
\[
A_r'(x_j)=T'(x_j)
=\rho\cos(x_j-\alpha_0),
\qquad j=1,2,3.
\]
If $\sin(x_j-\alpha_0)=0$ for some $j$, then
\[
\rho=|A_r'(x_j)|
\leq\sqrt{A_r'(x_j)^2+A_r''(x_j)^2},
\]
and the desired inequality follows.

\par\smallskip
Otherwise, consider the auxiliary function
\[
v(\sigma)=
\frac{A_r'(\sigma)-T'(\sigma)}
{\sin(\sigma-\alpha_0)},
\]
which is differentiable wherever
$\sin(\sigma-\alpha_0)\neq0$ and satisfies
$v(x_j)=0$ for $j=1,2,3$.
A direct computation gives
\[
v'(\sigma)=
\frac{
\rho+A_r''(\sigma)\sin(\sigma-\alpha_0)
-A_r'(\sigma)\cos(\sigma-\alpha_0)}
{\sin^2(\sigma-\alpha_0)}.
\]

\par\smallskip
Since $\sin(\sigma-\alpha_0)$ has exactly two
zeros modulo $2\pi$, at least one of the intervals $(x_1,x_2)$, $(x_2,x_3)$, or  $(x_3,x_1+2\pi)$ contains no such zero.
By the periodicity of $v$, the function vanishes
at both endpoints of each of these intervals.
Applying Rolle's theorem on an interval containing
no zero of $\sin(\sigma-\alpha_0)$, we obtain a
point $y_0$ at which $v'(y_0)=0$.
Thus,
\[
\rho=
A_r'(y_0)\cos(y_0-\alpha_0)
-A_r''(y_0)\sin(y_0-\alpha_0).
\]
By the Cauchy--Schwarz inequality and
Proposition~\ref{prop-angular}, we conclude that
\[
\begin{aligned}
\rho
&\leq\sqrt{A_r'(y_0)^2+A_r''(y_0)^2}=|L(re^{iy_0})|
\leq M_L(r),
\end{aligned}
\]
as desired.
\end{pf}

\par\smallskip
Combining Lemmas~\ref{lem-interpolation} and
\ref{lem-upper-interpolation} with
Theorem~\ref{thm-upper}, we obtain the sharp
upper growth bound for $\mathcal K_H^0$.

\begin{cor}
For every $f\in\mathcal K_H^0$ and every
$z\in\D$ with $|z|=r$, $0<r<1$, we have
\[
|f(z)|\leq M_L(r).
\]
The bound is sharp for each $0<r<1$, with
equality attained by $L$ at the points of
the circle $|z|=r$ where its modulus is maximal.
\end{cor}

\section{The sharp lower growth bound}
\label{sec-lower-bound}

We now establish the lower bound in
\eqref{eq-interpolation-bounds}.
Unlike the proof of the upper bound, the argument
here relies on a particular property of $A_r$,
namely, the sign of its second derivative.
Indeed, by \eqref{eq-derivatives A}, we have
\[
\begin{cases}
A_r''(\sigma)<0, & 0<\sigma<\pi,\\
A_r''(\sigma)>0, & \pi<\sigma<2\pi,
\end{cases}
\]
with $A_r''(0)=A_r''(\pi)=0$.

\begin{lem}\label{lem-lower-interpolation}
Let $0<r<1$ and let
$T(\sigma)=c_0+p\cos\sigma+q\sin\sigma$
be a trigonometric polynomial with real coefficients
that interpolates $A_r$ at three distinct points
modulo $2\pi$. Then
\[
\sqrt{p^2+q^2}
\geq
\min_{\sigma\in\mathbb R}
\sqrt{A_r'(\sigma)^2+A_r''(\sigma)^2}
=m_L(r).
\]
\end{lem}

\begin{pf}
Write $\rho=\sqrt{p^2+q^2}$ and
\[
m=m_L(r)
=\min_{\sigma\in\mathbb R}
\sqrt{A_r'(\sigma)^2+A_r''(\sigma)^2}.
\]
Suppose, to obtain a contradiction, that $\rho<m$. Notice that a straightforward calculation shows
\[
T'(\sigma)^2+T''(\sigma)^2=\rho^2,
\qquad \sigma\in\mathbb R.
\]
Let $H=A_r-T$.
Since $H$ is $2\pi$-periodic and vanishes at three
distinct points modulo $2\pi$, Rolle's theorem
applied to each of the three consecutive arcs
ensures that $H'$ has at least three distinct
zeros modulo $2\pi$.

\par\smallskip
Let $x$ be any zero of $H'$.
Then $A_r'(x)=T'(x)$ and
\[
A_r'(x)^2+A_r''(x)^2
\geq m^2>\rho^2
=T'(x)^2+T''(x)^2.
\]
Since $A_r'(x)^2=T'(x)^2$, it follows that
$|A_r''(x)|>|T''(x)|$.
Thus, $A_r''(x)\neq0$ and
\begin{equation}\label{eq-sign-H}
\operatorname{sgn}H''(x)
=\operatorname{sgn}\bigl(A_r''(x)-T''(x)\bigr)
=\operatorname{sgn}A_r''(x).
\end{equation}
In particular, $H''(x)\neq0$, which shows that
every zero of $H'$ is simple.
Moreover, we establish the following facts
concerning the zeros of $H'$.

\par\smallskip
\noindent
{\rm (i) $H'(0)\neq0$ and $H'(\pi)\neq0$.}

\par\smallskip
We have just shown that $A_r''$ cannot vanish
at a zero of $H'$, whereas $A_r''(0)=A_r''(\pi)=0$.

\par\smallskip
\noindent
{\rm (ii) $H'$ has at most one zero in $(0,\pi)$.}

\par\smallskip
Since $A_r''<0$ in $(0,\pi)$, it follows from
\eqref{eq-sign-H} that $H''(x)<0$ at every
zero $x$ of $H'$ in this interval.
Consequently, for each such zero $x$, there
exists $\delta>0$ such that
\[
\begin{cases}
H'(\sigma)>0, & x-\delta<\sigma<x,\\
H'(\sigma)<0, & x<\sigma<x+\delta.
\end{cases}
\]

\par\smallskip
Suppose now that $H'$ has at least two zeros
in $(0,\pi)$.
Since all the zeros of $H'$ are simple and
$H'$ does not vanish at the endpoints of
this interval, we may choose two consecutive
zeros $x_1$ and $x_2$, with $x_1<x_2$, so that
$H'(\sigma)\neq0$ for $\sigma\in(x_1,x_2)$.

\par\smallskip
Choose $\delta>0$ sufficiently small so that
$x_1+\delta<x_2-\delta$ and
\[
\begin{cases}
H'(\sigma)<0, & x_1<\sigma<x_1+\delta,\\
H'(\sigma)>0, & x_2-\delta<\sigma<x_2.
\end{cases}
\]
By the intermediate value theorem, there must
be another zero of $H'$ in $(x_1,x_2)$,
contrary to the choice of $x_1$ and $x_2$.
This proves that $H'$ has at most one zero
in $(0,\pi)$.

\par\smallskip
\noindent
{\rm (iii) $H'$ has at most one zero in $(\pi,2\pi)$.}

\par\smallskip
The proof is analogous to that of (ii).
Indeed, since $A_r''>0$ in $(\pi,2\pi)$,
identity \eqref{eq-sign-H} implies that
$H''(x)>0$ at every zero $x$ of $H'$ in
this interval.
Thus, $H'$ changes sign from negative to
positive at each of its zeros, and the same
argument as above shows that there can be
at most one such zero.

\par\smallskip
Hence, under the assumption $\rho<m$, we have
shown that $H'$ has at most two zeros modulo
$2\pi$, counted with multiplicity.
This contradicts the existence of at least
three distinct zeros established by Rolle's
theorem.
We therefore conclude that $\rho\geq m$,
as desired.
\end{pf}
\par\smallskip
Combining Lemmas~\ref{lem-interpolation} and
\ref{lem-lower-interpolation} with
Theorem~\ref{thm-upper}, we obtain the sharp
lower growth bound for $\mathcal K_H^0$.

\begin{cor}
For every $f\in\mathcal K_H^0$ and every
$z\in\D$ with $|z|=r$, $0<r<1$, we have
\[
|f(z)|\geq m_L(r).
\]
The bound is sharp for each $0<r<1$, with
equality attained by $L$ at the points of
the circle $|z|=r$ where its modulus is minimal.
\end{cor}

\par\smallskip
This completes the proof of
Theorem~\ref{thm-main}.

\section{An independent geometric proof}
\label{sec-direct}

The proof of Theorem~\ref{thm-main} given above
relies on the reduction of the growth problem to
the family $\mathcal F_0$, whose members admit
an explicit representation.
We now present an independent proof that works directly
with mappings in $\mathcal K_H^0$.

\par\smallskip
The argument combines three ingredients:
a representation of $f(r)$ in terms of the angular
function $A_r$ introduced earlier, a sign-change property
of certain functions on the unit circle arising from
the convexity of $f(\D)$, and a counting argument
based on the argument principle that relates
the growth of $f$ to that of $L$.
It is worth noting that this approach does not
require the convexity of the domains $f(\D_r)$,
which, as recalled in Section~\ref{sec-auxiliary},
may fail for $\sqrt{2}-1<r<1$.

\par\smallskip
By the approximation theorem for harmonic mappings
(see \cite[Section~2.6]{Dur-harm}), applied to an
exhaustion of $f(\D)$ by bounded strictly convex
domains with analytic boundaries, we may assume
that $f(\D)$ is bounded and strictly convex and
that $f$ extends smoothly to the closed disk,
mapping $\partial\D$ homeomorphically onto
$\partial f(\D)$. We mention that a domain is said to be strictly convex if its boundary contains no line segments. 
Furthermore, by the invariance of $\mathcal K_H^0$
under rotations, we need only establish
the desired growth bounds at the point $z=r$,
$0<r<1$.

\par\smallskip
Recall that, for $0<r<1$,
$A_r(\sigma)=\Arg(1-re^{-i\sigma})$.
The power series expansion of the logarithm yields,
for $\sigma\in\mathbb R$,
\begin{equation}\label{eq-A series}
\begin{aligned}
A_r(\sigma)
&=\sum_{n=1}^\infty\frac{r^n}{n}\sin(n\sigma)
\quad\text{and}\quad
A_r'(\sigma)
&=\sum_{n=1}^\infty r^n\cos(n\sigma)\,.
\end{aligned}
\end{equation}
In particular, $A_r'$ is a real-analytic,
$2\pi$-periodic function with zero mean.
Moreover, by \eqref{eq-derivatives A},
\begin{equation}\label{eq-Poisson A}
1+2A_r'(\sigma)
=\frac{1-r^2}{1-2r\cos\sigma+r^2}
=P_r(\sigma),
\end{equation}
where $P_r$ is the Poisson kernel for the point
$z=r$.

\subsection{A sign-change lemma}

Under the assumptions made above, the boundary function $
\gamma(\sigma)=f(e^{i\sigma}),\ \sigma\in\R,$
is a continuous $2\pi$-periodic parametrization of
$\partial\Omega$, where $\Omega=f(\D)$, whose restriction
to $[0,2\pi)$ is a bijection onto $\partial\Omega$.
Moreover, $f$ is the Poisson integral of $\gamma$.

\par\smallskip
The following lemma involves the number
of sign changes of a continuous $2\pi$-periodic
function with finitely many zeros in $[0,2\pi)$. By periodicity, this number is
always even.

\begin{lem}\label{lem-sign}
Let $\Omega$ be a bounded strictly convex domain
and let $\gamma:\R\to\partial\Omega$ be a continuous
$2\pi$-periodic function whose restriction to
$[0,2\pi)$ is a bijection onto $\partial\Omega$.
Suppose that $u$ is a real-valued, $2\pi$-periodic,
real-analytic function, not identically zero,
such that
\begin{equation}\label{eq-orthogonality}
\int_0^{2\pi}u(\sigma)\,d\sigma
=
\int_0^{2\pi}u(\sigma)
\gamma(\sigma)\,d\sigma
=0.
\end{equation}
Then $u$ has at least four sign changes in
$[0,2\pi)$.
\end{lem}

\begin{pf}
Since $u$ is real-analytic, it has finitely many zeros in $[0,2\pi)$ by the identity theorem (indeed, the existence of an accumulation point of the zeros would imply that $u$ is identically equal to zero).
Moreover, the first condition in
\eqref{eq-orthogonality} implies that $u$
takes both positive and negative values.
Since the number of sign changes is even,
it suffices to rule out the possibility that
$u$ has exactly two sign changes.

\par\smallskip
Suppose, in order to obtain a contradiction,
that this is the case.
Replacing $u$ by $-u$ if necessary, we may
assume that there are $a<b<a+2\pi$ such that
$u\geq0$ on $(a,b)$ and $u\leq0$ on
$(b,a+2\pi)$.

\par\smallskip
Set $p=\gamma(a)$ and $q=\gamma(b)$, and
consider the two arcs of $\partial\Omega$
joining $p$ and $q$. Namely,
\[
\Gamma_1=\gamma([a,b])
\quad\text{and}\quad
\Gamma_2=\gamma([b,a+2\pi]).
\]
Since $\Omega$ is strictly convex, the line
$\ell$ through $p$ and $q$ meets $\partial\Omega$
only at these two points and separates
$\Gamma_1\setminus\{p,q\}$ from
$\Gamma_2\setminus\{p,q\}$.

\par\smallskip
Let
\[
\phi(\zeta)=\operatorname{Re}(c\zeta)+d,
\qquad c\in\C\setminus\{0\},\quad d\in\R,
\]
be a real affine function whose zero set is $\ell$.
Replacing $\phi$ by $-\phi$ if necessary, we may
assume that
\[
\phi>0\quad\text{on }\Gamma_1\setminus\{p,q\}
\quad\text{and}\quad
\phi<0\quad\text{on }\Gamma_2\setminus\{p,q\}.
\]
Thus, for all $\sigma\in\mathbb R$, we have $u(\sigma)\phi(\gamma(\sigma))\geq0$,
with strict inequality except at the finitely
many zeros of $u$ in each period. Hence
\[
\int_0^{2\pi}
u(\sigma)\phi(\gamma(\sigma))\,d\sigma>0.
\]
On the other hand, by \eqref{eq-orthogonality},
\[
\int_0^{2\pi}
u(\sigma)\phi(\gamma(\sigma))\,d\sigma
=
\operatorname{Re}\left(
c\int_0^{2\pi}u(\sigma)\gamma(\sigma)\,d\sigma
\right)+d\int_0^{2\pi}u(\sigma)\,d\sigma
=0.
\]
This is a contradiction. Therefore $u$ has at least
four sign changes.
\end{pf}

\subsection{A winding number lemma}

The following lemma relates the number of zeros
of a periodic function $u$ to the winding number
of the planar curve $u-iu'$. For a closed curve
$C$ and a point $w_0\notin C$, we denote by
$\operatorname{wind}(C,w_0)$ the winding number
of $C$ around $w_0$.

\begin{lem}\label{lem-winding}
Let $u$ be a real-valued, $2\pi$-periodic function
of class $C^2$, and assume that the function
$U=u-iu'$ does not vanish on $\R$.
Then $u$ has finitely many zeros in $[0,2\pi)$,
all of them simple, and their number equals
$2\operatorname{wind}(U,0)$, where $U$ is regarded
as a closed curve on $[0,2\pi]$.
\end{lem}

\begin{pf}
The idea of the proof is to count the zeros of $u$
by determining which values of the argument of $U$
correspond to these zeros and how many times each
of these values is attained during one period.

\par\smallskip
If $u(\sigma_0)=0$, then $u'(\sigma_0)\neq0$,
since $U(\sigma_0)\neq0$. Thus the zeros of $u$
are simple. Moreover, the zeros of $u$ are isolated. Indeed, if a sequence of zeros converged, say, to $\sigma_0$, then, by Rolle's theorem, between consecutive zeros of $u$ there would be zeros of $u'$, forming a sequence that also converged to $\sigma_0$. By continuity, $u(\sigma_0)=u'(\sigma_0)=0$, a contradiction. 
By compactness of $[0,2\pi]$, there are only
finitely many zeros in $[0,2\pi)$.

\par\smallskip
Let $\theta$ be a continuous determination of
the argument of $U$, so that $U=|U|e^{i\theta}$.
Then $\theta$ is of class $C^1$ and satisfies
\begin{equation} \label{eq-theta'}
\theta'(\sigma)
=\operatorname{Im}\frac{U'(\sigma)}{U(\sigma)}
\end{equation}
and
\[
\theta(\sigma+2\pi)=\theta(\sigma)+2\pi W,
\qquad \sigma\in\R,
\]
where $W=\operatorname{wind}(U,0)$.
Since $u(\sigma)=|U(\sigma)|\cos\theta(\sigma)$
and $U$ does not vanish, we have $u(\sigma)=0$
if and only if $\theta(\sigma)$ belongs to the
set $\Lambda=\pi/2+\pi\mathbb Z$.
At any such point, we have $U=-iu'$ and
$U'=u'-iu''$, so that
\[
\theta'(\sigma)
=\operatorname{Im}\left(
i+\frac{u''(\sigma)}{u'(\sigma)}
\right)=1,
\]
in view of \eqref{eq-theta'}.

\par\smallskip
Since $\theta$ is of class $C^1$ and
$\theta'(\sigma)=1$ whenever $\theta(\sigma)\in\Lambda$,
the function $\theta$ is strictly increasing in
a neighborhood of every point at which it attains
a value in $\Lambda$. It follows that each value
$c\in\Lambda$ can be attained at most once: if $\sigma_1<\sigma_2$ were two consecutive
solutions of $\theta(\sigma)=c$, then $\theta-c$
would be positive immediately to the right of
$\sigma_1$ and negative immediately to the left
of $\sigma_2$. By the intermediate value theorem,
there would be another solution of
$\theta=c$ in $(\sigma_1,\sigma_2)$, which is
a contradiction.

\par\smallskip
We now show that $W\geq0$.
Suppose, on the contrary, that $W<0$.
Since $W$ is an integer, we have
\[
\theta(\sigma_0)-\theta(\sigma_0+2\pi)
=-2\pi W\geq2\pi,
\]
for any fixed $\sigma_0$. 
Since consecutive elements of $\Lambda$ are
separated by a distance of $\pi$, there exists
$c\in\Lambda$ such that
\[
\theta(\sigma_0+2\pi)<c<\theta(\sigma_0).
\]
Using then the intermediate value theorem, we have the existence of 
$\sigma_1\in(\sigma_0,\sigma_0+2\pi)$ for which $\theta(\sigma_1)=c$.
But, as before, $\theta'(\sigma_1)=1$ implies that $\theta<c$ immediately to the left of $\sigma_1$, say at a point $\sigma^*$. By the intermediate value theorem, 
there would be another solution of $\theta=c$ in $(\sigma_0,\sigma^*)$, a contradiction to the uniqueness of such solutions. Hence $W\geq0$.

\par\smallskip
Fix a point $\sigma_0$ for which $\theta(\sigma_0)\notin\Lambda$. Note that we have thus established a one-to-one
correspondence, given by $\sigma\mapsto\theta(\sigma)$,
between the zeros of $u$ in
$[\sigma_0,\sigma_0+2\pi)$ and the elements of
$\Lambda$ in the interval
$(\theta(\sigma_0),\theta(\sigma_0+2\pi))$.

\par\smallskip
Since $\theta(\sigma_0)\notin\Lambda$, there
exists an integer $k$ such that
\[
\frac{\pi}{2}+k\pi<\theta(\sigma_0)
<\frac{\pi}{2}+(k+1)\pi.
\]
Using the identity
$\theta(\sigma_0+2\pi)=\theta(\sigma_0)+2\pi W$,
we obtain
\[
\frac{\pi}{2}+(k+2W)\pi
<\theta(\sigma_0+2\pi)
<\frac{\pi}{2}+(k+2W+1)\pi.
\]
If $W>0$, the elements of $\Lambda$ in the interval
$(\theta(\sigma_0),\theta(\sigma_0+2\pi))$
are precisely the numbers
$\pi/2+j\pi$, $j=k+1,\ldots,k+2W$. Thus there are exactly $2W$ such elements.
The conclusion also holds when $W=0$,
since in this case the interval is empty. Hence there are exactly $2W$ elements of
$\Lambda$ in the interval
$(\theta(\sigma_0),\theta(\sigma_0+2\pi))$. This implies that $u$ has exactly
$2W$ zeros in $[\sigma_0,\sigma_0+2\pi)$
and, by periodicity, also in $[0,2\pi)$, which ends the proof.
\end{pf}

\subsection{Geometric proof of Theorem~\ref{thm-main}}

In view of the reductions made at the beginning
of this section, it suffices to prove that
\[
m_L(r)\leq |f(r)|\leq M_L(r),
\qquad 0<r<1,
\]
under the assumptions that $f(\D)$ is bounded
and strictly convex and that $f$ has a smooth
extension to the closed disk, mapping $\partial\D$
homeomorphically onto $\partial f(\D)$.

\par\smallskip
Write $f=h+\overline g$, with
$h(z)=\sum_{n\geq1}a_nz^n$ and
$g(z)=\sum_{n\geq1}b_nz^n$, so that $a_1=1$
and $b_1=0$.
Since $f$ is the Poisson integral of its boundary
function $\gamma$, the Fourier coefficients of
$\gamma$ are $a_n$ for $n\geq1$,
$\overline{b_{-n}}$ for $n\leq-1$, and
$f(0)=0$ for $n=0$.
In particular,
\[
\int_0^{2\pi}\gamma(\sigma)\,d\sigma=0,
\qquad
\int_0^{2\pi}\gamma(\sigma)e^{-i\sigma}\,d\sigma=2\pi,
\qquad
\int_0^{2\pi}\gamma(\sigma)e^{i\sigma}\,d\sigma=0,
\]
and, consequently,
\begin{equation}\label{eq-moments}
\int_0^{2\pi}\gamma(\sigma)\cos\sigma\,d\sigma=\pi
\qquad\text{and}\qquad
\int_0^{2\pi}\gamma(\sigma)\sin\sigma\,d\sigma=i\pi.
\end{equation}
By \eqref{eq-Poisson A} and the fact that
$\gamma$ has zero mean,
\begin{equation}\label{eq-f(r) A}
f(r)=\frac1{2\pi}\int_0^{2\pi}
P_r(\sigma)\gamma(\sigma)\,d\sigma
=\frac1\pi\int_0^{2\pi}
A_r'(\sigma)\gamma(\sigma)\,d\sigma.
\end{equation}

\par\smallskip
Write $w=f(r)=a+ib$, with $a,b\in\R$, and
consider the function
\[
u(\sigma)=A_r'(\sigma)-a\cos\sigma-b\sin\sigma,
\qquad \sigma\in\R.
\]
It is real-analytic and $2\pi$-periodic, and
it is not identically zero, since, by
\eqref{eq-A series}, the coefficient of
$\cos 2\sigma$ in its Fourier expansion
equals $r^2$.
Moreover, $\int_0^{2\pi}u(\sigma)\,d\sigma=0$
and, by \eqref{eq-moments} and \eqref{eq-f(r) A}, we have that
\[
\int_0^{2\pi}u(\sigma)\gamma(\sigma)\,d\sigma
=\pi w-\pi a-i\pi b=0, 
\]
that is, that $u$ satisfies \eqref{eq-orthogonality}.
Hence, by Lemma~\ref{lem-sign}, $u$ has at
least four sign changes in $[0,2\pi)$.

\par\smallskip
Let us now compute the curve $U=u-iu'$.
By Proposition~\ref{prop-angular},
$A_r'-iA_r''=L(re^{i\sigma})$, while
\[
(a\cos\sigma+b\sin\sigma)
-i(-a\sin\sigma+b\cos\sigma)
=(a-ib)e^{i\sigma}=\overline w\,e^{i\sigma}.
\]
Therefore $U(\sigma)=L(re^{i\sigma})-\overline w\,e^{i\sigma}
=e^{i\sigma}\bigl(C(\sigma)-\overline w\bigr),$
where $
C(\sigma)=e^{-i\sigma}L(re^{i\sigma}).$

\par\smallskip
Since $L$ is an orientation-preserving univalent
mapping with $L(0)=0$, the winding number of the
curve $\sigma\mapsto L(re^{i\sigma})$ around the
origin is $1$. Thus, by the additivity of the
winding number under multiplication of curves, $\operatorname{wind}(C,0)=1-1=0.$

\par\smallskip
Recall that $|C(\sigma)|=|L(re^{i\sigma})|$. Therefore, the trace of $C$ is contained in the
closed annulus $\{\zeta\in\C:m_L(r)\leq|\zeta|\leq M_L(r)\}$. Since the winding number is constant on each
connected component of the complement of the
trace of a closed curve, we have
\[
\operatorname{wind}(C,\zeta)
=\operatorname{wind}(C,0)=0
\]
whenever $|\zeta|<m_L(r)$.
Indeed, in this case $\zeta$ and the origin belong
to the same connected component of the complement
of the trace of $C$.
On the other hand, if $|\zeta|>M_L(r)$, then
$\zeta$ belongs to the unbounded component of
this complement, and hence
$\operatorname{wind}(C,\zeta)=0$.

\par\smallskip
Suppose now that $|w|<m_L(r)$ or $|w|>M_L(r)$.
Then $\overline w$ does not belong to the trace
of $C$ and $\operatorname{wind}(C,\overline w)=0$.
Thus, the function $U(\sigma)=e^{i\sigma}(C(\sigma)-\overline w)$ does not vanish, and
\[
\operatorname{wind}(U,0)
=1+\operatorname{wind}(C,\overline w)=1.
\]
By Lemma~\ref{lem-winding}, the function $u$
has exactly two zeros in $[0,2\pi)$.
This contradicts Lemma~\ref{lem-sign}, according
to which $u$ has at least four sign changes.
Therefore, $m_L(r)\leq|f(r)|\leq M_L(r),$ 
as desired.

\par\smallskip
By the approximation argument and the rotational
invariance discussed at the beginning of this
section, we obtain \eqref{eq-desig-main} for
every $f\in\mathcal K_H^0$.
The sharpness of both bounds follows from the
fact that $L\in\mathcal K_H^0$.
This completes the independent proof of
Theorem~\ref{thm-main}.

\section*{AI disclosure}

Before using AI tools, the authors had established
Theorem~\ref{thm-main1} and used it to reduce the
upper growth problem to $\mathcal F_0$ and, by means
of the supporting-line argument in
Lemma~\ref{lem:support}, the lower growth problem
to $\mathcal F_0$ for $0<r\leq\sqrt{2}-1$.
It remained to extend the latter reduction to all
radii and to determine $M(\mathcal F_0,r)$ and
$m(\mathcal F_0,r)$.

\par\smallskip
With the assistance of Claude (Anthropic, Opus 5.5) and
ChatGPT (OpenAI, GPT-6.2), we determined
$M(\mathcal F_0,r)$ and $m(\mathcal F_0,r)$ and
verified that they coincide with $M_L(r)$ and
$m_L(r)$, respectively. ChatGPT also assisted
with the symbolic computations in Remark~1.
Through a sustained mathematical dialogue with
ChatGPT, drawing on bibliographical sources, suggestions, and ideas
provided by the authors, and involving several
attempts and refinements, we obtained the convex
parametrization leading to
Theorem~\ref{thm:shear-fibres} which provides one of the key tools to complete the proof of
Theorem~\ref{thm-upper} (ii).

\par\smallskip
At the final stage of the project, when asked
to review the manuscript, Claude proposed a preliminary version of the independent geometric proof presented in Section~\ref{sec-direct}. The proposed proof was corrected and simplified by the authors.
The manuscript was subsequently revised
with the aid of ChatGPT for editorial purposes.

\par\smallskip
The authors have verified all mathematical
arguments and computations.

\end{document}